\documentclass[preprint,12pt,numbers]{elsarticle}
\usepackage[T1]{fontenc}
\usepackage{lmodern,amsmath,amssymb,amsthm}
\numberwithin{equation}{section}

\newtheorem{theorem}{Theorem}[section]
\newtheorem{proposition}[theorem]{Proposition}
\newtheorem{lemma}[theorem]{Lemma}

\theoremstyle{definition}

\theoremstyle{remark}
\newtheorem{remark}[theorem]{Remark}

\DeclareMathOperator{\Tr}{Tr}
\DeclareMathOperator{\Nm}{N}
\DeclareMathOperator{\tr}{tr}

\newcommand{\F}{\mathbb F}
\newcommand{\Q}{\mathcal Q}
\newcommand{\ind}{\mathbf 1}

\journal{Advances in Mathematics}
\myfooterfont{\scriptsize\itshape}
\date{15 Sep 2026}

\begin{document}

\begin{frontmatter}
\title{New infinite families of Cameron--Liebler line classes}
\author[sustech]{Qing Xiang}
\ead{xiangq@sustech.edu.cn}

\author[hit]{Haode Yan}
\ead{yanhd@hit.edu.cn}

\author[ynu]{Hanlin Zou}
\ead{zouhanlin@ynu.edu.cn}

\address[sustech]{Department of Mathematics and
Shenzhen International Center for Mathematics,
Southern University of Science and Technology,
Shenzhen, China}

\address[hit]{School of Science,
Harbin Institute of Technology,
Shenzhen 518055, China}

\address[ynu]{School of Mathematics and Statistics,
Yunnan University, Kunming 650091, China}

\begin{abstract}

We construct nontrivial Cameron--Liebler line classes
in $\mathrm{PG}(3,q)$ with parameter
$x=\frac{(q-2)(q+1)}{2}$ for $q=2^h$, where $h>1$
is odd, and with parameter
$x=\frac{(q-3)(q+1)}{2}$ for all prime powers
$q>3$ satisfying $q\equiv3,11\pmod{12}$.
Our constructions include the parameter pairs
$(q,x)=(32,495)$ and $(27,336)$ previously
obtained by Rodgers.
To our knowledge, the construction in characteristic
$2$ gives the second infinite family of nontrivial
Cameron--Liebler line classes for even $q$.
Each line class is invariant under a cyclic group
of collineations of order $q^2+q+1$.
Using moment identities and an integrality criterion,
we construct point sets on the Klein quadric.
We verify the criterion for tight sets by showing
that the associated nonprincipal additive character
sums take the two prescribed values, and obtain
Cameron--Liebler line classes through the Klein
correspondence.

\end{abstract}

\end{frontmatter}

\section{Introduction}

Let $\F_q$ be the finite field with $q$ elements, where
$q$ is a prime power.
Let $\mathrm{PG}(3,q)$ denote the three-dimensional
projective space over $\F_q$.
A spread of $\mathrm{PG}(3,q)$ is a set of lines
that partitions its points.
Let $\mathcal L$ be a set of lines of $\mathrm{PG}(3,q)$.
We call $\mathcal L$ a \emph{Cameron--Liebler line class
with parameter $x$} if
$|\mathcal L\cap\mathcal S|=x$ for every spread
$\mathcal S$ of $\mathrm{PG}(3,q)$.
In this case, $|\mathcal L|=x(q^2+q+1)$.
For example, the set of all lines through a fixed
point $P$ of $\mathrm{PG}(3,q)$ and the set of all
lines contained in a fixed plane $\pi$ of
$\mathrm{PG}(3,q)$ are Cameron--Liebler line classes
with parameter $x=1$.
If $P\notin\pi$, the union of these two sets is a
Cameron--Liebler line class with parameter $x=2$.
These examples with parameter $x=1$ or $2$ are
called trivial.
The complement of a Cameron--Liebler line class
with parameter $x$ in the set of all lines of
$\mathrm{PG}(3,q)$ is a Cameron--Liebler line class
with parameter $q^2+1-x$.
Thus, up to complementation, we may restrict attention
to nonempty proper Cameron--Liebler line classes
with $1\le x\le\frac{q^2+1}{2}$.

Cameron--Liebler line classes were introduced by
Cameron and Liebler \cite{CameronLiebler} in their
study of collineation groups of $\mathrm{PG}(3,q)$
having the same number of orbits on points and lines.
Penttila \cite{PenttilaThesis,Penttila} introduced
the term ``Cameron--Liebler line class'' and studied
their properties.
Bruen and Drudge \cite{BruenDrudge} constructed the
first infinite family of nontrivial Cameron--Liebler
line classes with parameter $\frac{q^2+1}{2}$ for every
odd prime power $q$.
Further constructions with this parameter were
obtained by Cossidente and Pavese
\cite{CossidentePavese2017,CossidentePavesePGL,
CossidentePavese2019} and by Gavrilyuk, Matkin,
and Penttila \cite{GavrilyukMatkinPenttila}.
Families with parameter $\frac{q^2-1}{2}$ for
$q\equiv5,9\pmod{12}$ were constructed by
De Beule, Demeyer, Metsch, and Rodgers
\cite{DeBeuleEtAl} and by Feng, Momihara, and Xiang
\cite{FengMomiharaXiang}. Gavrilyuk and Metsch \cite{GavrilyukMetsch}
constructed a Cameron--Liebler line class in
$\mathrm{PG}(3,5)$ with parameter $10$.
For even $q$, Govaerts and Penttila
\cite{GovaertsPenttila} constructed a nontrivial
Cameron--Liebler line class in $\mathrm{PG}(3,4)$
with parameter $7$, and further examples for
particular field orders were found by Rodgers
\cite{Rodgers}.
Feng, Momihara, Rodgers, Xiang, and Zou \cite{Feng}
constructed an infinite family with parameter
$\frac{(q+1)^2}{3}$ for all prime powers
$q\equiv2\pmod3$.
In particular, their construction gave the first
infinite family of nontrivial Cameron--Liebler
line classes for even $q$.

Nonexistence and classification results for
Cameron--Liebler line classes have also been obtained.
Metsch \cite{Metsch} proved that no Cameron--Liebler
line class in $\mathrm{PG}(3,q)$ exists with parameter $3\le x\le q\sqrt[3]{\frac{q}{2}}-\frac{2q}{3}$. Gavrilyuk and Metsch \cite{GavrilyukMetsch} obtained
a modular equality relating the parameter to the
number of lines of the class through a point or
contained in a plane, yielding further nonexistence
results.
The classification in $\mathrm{PG}(3,4)$ was completed
by Gavrilyuk and Mogilnykh \cite{GavrilyukMogilnykh},
who also treated the corresponding problem in
$\mathrm{PG}(n,4)$.
Gavrilyuk and Matkin \cite{GavrilyukMatkin} completed
the classification in $\mathrm{PG}(3,5)$.

The notion of Cameron--Liebler line classes has been
generalized to several other settings.
Rodgers, Storme, and Vansweevelt
\cite{RodgersStormeVansweevelt} studied
Cameron--Liebler $k$-classes in $\mathrm{PG}(2k+1,q)$.
Blokhuis, De Boeck, and D'haeseleer
\cite{BlokhuisDeBoeckDhaeseleer} gave equivalent
definitions and classification results for
Cameron--Liebler sets of $k$-spaces in
$\mathrm{PG}(n,q)$.
De Boeck, Rodgers, Storme, and \v{S}vob
\cite{DeBoeckEtAl} studied Cameron--Liebler sets
of generators in finite classical polar spaces.
In the affine setting, Cameron--Liebler line
classes in $\mathrm{AG}(3,q)$ were studied by
D'haeseleer, Mannaert, Storme, and \v{S}vob
\cite{DhaeseleerEtAl}, and Cameron--Liebler
$k$-sets in $\mathrm{AG}(n,q)$ were studied by
D'haeseleer, Ihringer, Mannaert, and Storme
\cite{DhaeseleerIhringerMannaertStorme}.
The characteristic functions of Cameron--Liebler
line classes in $\mathrm{PG}(3,q)$ are Boolean
degree $1$ functions on the Grassmann graph of
two-dimensional subspaces of $\F_q^4$; see
Filmus and Ihringer \cite{FilmusIhringer}.
For fixed $q$ and $k\ge2$, Ihringer
\cite{Ihringer2024} proved that all Boolean
degree $1$ functions on the $k$-dimensional
subspaces of $\F_q^n$ are trivial when $n$
is sufficiently large.
We refer to the survey by Ihringer
\cite{IhringerSurvey} for further results and
connections with association schemes and
Boolean functions.

Rodgers \cite[Section~4.3]{Rodgers} constructed
Cameron--Liebler line classes in $\mathrm{PG}(3,q)$
with parameter pairs $(q,x)=(32,495)$ and $(27,336)$.
These parameter pairs are not covered by the
infinite families described above.
In this paper, we give constructions of
Cameron--Liebler line classes with parameters
$\frac{(q-2)(q+1)}{2}$ and $\frac{(q-3)(q+1)}{2}$
that include these two parameter pairs.
Our main result is the following.

\begin{theorem}\label{thm:main}
Let $q>3$ be a prime power.
In each of the following cases there exists a
nontrivial Cameron--Liebler line class in
$\mathrm{PG}(3,q)$ with parameter $x$.
\begin{enumerate}
\renewcommand{\theenumi}{\roman{enumi}}
\renewcommand{\labelenumi}{(\theenumi)}
\item $q=2^h$ with $h$ odd and
      $x=\dfrac{(q-2)(q+1)}{2}$.
\item $q\equiv3,11\pmod{12}$ and
      $x=\dfrac{(q-3)(q+1)}{2}$.
\end{enumerate}
In both cases the line class is invariant under
a cyclic group of collineations of $\mathrm{PG}(3,q)$
of order $q^2+q+1$.
\end{theorem}

Note that a prime power $q$ satisfies
$q\equiv3\pmod{12}$ if and only if $q=3^h$
for some odd positive integer $h$.
We treat the two congruence classes in
Theorem~\ref{thm:main}(ii) separately. We give an overview of our constructions.
Under the Klein correspondence, the lines of
$\mathrm{PG}(3,q)$ correspond to the points of
the hyperbolic quadric $Q^+(5,q)$; see
\cite{Hirschfeld,Taylor}.
Cameron--Liebler line classes with parameter $x$
correspond to $x$-tight sets of this quadric.
The intersection properties of tight sets in
finite polar spaces were studied by Bamberg,
Kelly, Law, and Penttila \cite{BambergEtAl}.
We use the criterion of
\cite[Result~2.2]{Feng} to verify that the point
sets in our constructions correspond to
Cameron--Liebler line classes. In each construction, we define a real-valued
function $g$ on $\F_{q^3}$ that depends only on
the norm of its argument.
We then define a function $f$ on
$\F_{q^3}\oplus\F_{q^3}$ by summing $g$ over
the solutions of a linear equation and dividing
the sum by $q$.
The first two moments of $g$ determine those of $f$.
We show that, if $f$ is integer-valued, then it
takes only the values $0$ and $1$ outside the origin.
The nonzero vectors on which $f=1$ determine
a point set on the Klein quadric.
An additive character sum identity and the
invariance properties of $f$ then yield a
Cameron--Liebler line class invariant under a
cyclic group of order $q^2+q+1$. In characteristics $2$ and $3$, we define $g$
using additive characters and a subset
$\mathcal A\subseteq\F_q^*$ satisfying
$-\mathcal A=\mathcal A$.
The resulting parameter is $x=(q+1)|\mathcal A|$.
In characteristic $2$, we choose $\mathcal A_2$
with $|\mathcal A_2|=\frac{q-2}{2}$ and prove
integrality using an elementary divisibility
argument for quadratic exponential sums over $\F_2$.
In characteristic $3$, we choose $\mathcal A_3$
with $|\mathcal A_3|=\frac{q-3}{2}$ and use
multiplicative Fourier inversion and valuation
estimates for Gauss and Jacobi sums.
These estimates follow from Stickelberger's
valuation formula \cite{Stickelberger} and
a cyclic ternary digit-sum inequality. For $q\equiv11\pmod{12}$, we retain the definition
of $f$ and use the quadratic character of $\F_q$
to define $g$.
The first two moments of $g$ have the same
expressions as those in characteristic $3$.
To establish the integrality of $f$, we express
$g(u)$ in terms of the number of solutions of
a cubic equation over $\F_q$.
This allows us to apply Ax's divisibility theorem
\cite{Ax} to a homogeneous cubic polynomial
in four variables.

The paper is organized as follows.
Section~\ref{sec:prelim} recalls the basic facts
about finite fields, characters, and Gauss and
Jacobi sums used in the proofs.
Section~\ref{sec:common} introduces the function
$f$ and shows how its integrality yields a
Cameron--Liebler line class.
Sections~\ref{sec:binary} and~\ref{sec:ternary}
give the constructions in characteristics
$2$ and $3$, respectively.
Section~\ref{sec:odd-extension} gives the
construction for $q\equiv11\pmod{12}$ and
completes the proof of Theorem~\ref{thm:main}.
Section~\ref{sec:conclusion} concludes the paper.
The auxiliary result on quadratic exponential sums
and the cyclic ternary digit-sum inequality
are proved in the appendix.

\section{Preliminaries}\label{sec:prelim}

\subsection{Finite fields, characters and Fourier inversion}
\label{prel:sec:characters}

Let $q=p^h$, where $p$ is a prime and $h$ is a positive integer.
We denote by $\mathbb F_q$ the finite field with $q$ elements.
Let $\mathbb F_{q_0}$ be a subfield of $\mathbb F_q$,
and write $q=q_0^e$ for some positive integer $e$.
For $a\in\mathbb F_q$, the relative trace and norm are defined by
\begin{equation}
\label{prel:eq:trace-norm}
 \operatorname{Tr}_{\mathbb F_q/\mathbb F_{q_0}}(a)  =\sum_{i=0}^{e-1}a^{q_0^i}
\end{equation}
and
\begin{equation*}
 \operatorname{N}_{\mathbb F_q/\mathbb F_{q_0}}(a)=a^{\frac{q-1}{q_0-1}},
\end{equation*}
respectively.
Each nonzero element of $\mathbb F_{q_0}$ has exactly
$\frac{q-1}{q_0-1}$ preimages under the norm map.

Taking $q_0=p$ in \eqref{prel:eq:trace-norm} gives
the absolute trace from $\F_q$ to its prime field $\F_p$.
An additive character of $\F_q$ is a homomorphism
from $(\F_q,+)$ to $\mathbb C^*$.
Fix $\zeta_p=\exp(\frac{2\pi i}{p})$.
Every additive character of $\F_q$ has the form $a\longmapsto \zeta_p^{\Tr_{\F_q/\F_p}(ca)}$
for a unique $c\in\F_q$.
The case $c=0$ gives the principal character,
which is identically equal to $1$.
The case $c=1$ gives the canonical additive character,
denoted by $\psi_{\F_q}(a)=\zeta_p^{\Tr_{\F_q/\F_p}(a)}$.
For every $c\in\F_q$, the orthogonality relation gives
\[
  \sum_{a\in\F_q}\psi_{\F_q}(ca)
  =
  \begin{cases}
    q, & c=0,\\
    0, & c\ne0.
  \end{cases}
\]
By transitivity of trace in the tower
$\F_p\subseteq\F_{q_0}\subseteq\F_q$,
the canonical additive characters satisfy $  \psi_{\F_q}(a)
  =\psi_{\F_{q_0}}\bigl(\Tr_{\F_q/\F_{q_0}}(a)\bigr)$ for all $a\in\F_q$.

A multiplicative character of $\mathbb F_q$ is a homomorphism
$\chi:\mathbb F_q^*\to\mathbb C^*$.
The principal character, denoted by $1$, is defined by
$1(a)=1$ for every $a\in\mathbb F_q^*$.
All the multiplicative characters of $\F_q$ form a cyclic group
$\widehat{\mathbb F_q^*}$ of order $q-1$ under pointwise
multiplication. Thus every multiplicative character is a power
of a generator of this group. The orthogonality relations are
\[
 \sum_{a\in\mathbb F_q^*}\chi(a)
 =
 \begin{cases}
 q-1,&\chi=1,\\
 0,&\chi\ne1.
 \end{cases}
\]
For $a\in\F_q^*$,
\begin{equation}
\label{prel:eq:multorth}
 \sum_{\chi\in\widehat{\F_q^*}}\chi(a)
 =
 \begin{cases}
 q-1,&a=1,\\
 0,&a\ne1.
 \end{cases}
\end{equation}
We extend every multiplicative character to $\mathbb F_q$
by setting $\chi(0)=0$, including the principal character.

Let $G$ be a finite abelian group, written multiplicatively,
and let $\widehat G$ denote its character group, consisting
of homomorphisms $\chi:G\to\mathbb C^*$.
The orthogonality relation \eqref{prel:eq:multorth} holds with
$\F_q^*$ and $q-1$ replaced by $G$ and $|G|$, respectively.
For a function $A_0:G\to\mathbb C$, its Fourier transform
is defined by
\begin{equation}
\label{prel:eq:Fourier-transform}
 \widehat A_0(\chi)
 =\sum_{a\in G}A_0(a)\chi(a)
 \qquad(\chi\in\widehat G).
\end{equation}
The orthogonality relation for characters of $G$
gives the inversion formula
\begin{equation}
\label{prel:eq:Fourier-inversion}
 A_0(b)
 =\frac{1}{|G|}
  \sum_{\chi\in\widehat G}
  \widehat A_0(\chi)\chi(b)^{-1}
 \qquad(b\in G).
\end{equation}

\subsection{Gauss sums}
\label{prel:sec:gauss}
\label{prel:sec:quadratic}
We recall the definition and basic properties of
Gauss sums from \cite[Chapter~5]{LidlNiederreiter}. For $\chi\in\widehat{\F_q^*}$, the Gauss sum is defined by
\[
 G_q(\chi)=\sum_{a\in\F_q^*}\psi_{\F_q}(a)\chi(a).
\]
For the principal character, we have $G_q(1)=-1$.
For every nonprincipal multiplicative character $\chi$, we have
\begin{equation}\label{prel:eq:gauss-basic}
  G_q(\chi)G_q(\chi^{-1})=\chi(-1)q.
\end{equation}
In particular, every Gauss sum is nonzero.

For odd $q$, let $\eta$ be the quadratic character of $\F_q^*$,
defined by $\eta(a)=1$ for nonzero squares and
$\eta(a)=-1$ for nonsquares, with $\eta(0)=0$.
Since $\eta^{-1}=\eta$, \eqref{prel:eq:gauss-basic} gives $G_q(\eta)^2=\eta(-1)q$.
The following formula evaluates a quadratic additive-character sum
in terms of $G_q(\eta)$.

\begin{lemma}
\label{prel:lem:quadratic}
Suppose that $q$ is odd.
For $u\in\F_q^*$ and $v,w\in\F_q$,
\[
 \sum_{z\in\F_q}\psi_{\F_q}(uz^2+vz+w)
 =
 \eta(u)G_q(\eta)
 \psi_{\F_q}\left(w-\frac{v^2}{4u}\right).
\]
\end{lemma}

\begin{proof}
Completing the square gives
\[
 uz^2+vz+w
 =u\left(z+\frac{v}{2u}\right)^2+w-\frac{v^2}{4u}.
\]
With the substitution $t=z+\frac{v}{2u}$, we obtain
\[
 \sum_{z\in\F_q}\psi_{\F_q}(uz^2+vz+w)
 =
 \psi_{\F_q}\left(w-\frac{v^2}{4u}\right)
 \sum_{t\in\F_q}\psi_{\F_q}(ut^2).
\]
To evaluate the remaining sum, put $a=t^2$.
For each $a\in\F_q$, the equation $t^2=a$ has
$1+\eta(a)$ solutions. Hence
\[
 \begin{aligned}
 \sum_{t\in\F_q}\psi_{\F_q}(ut^2)
 &=\sum_{a\in\F_q}(1+\eta(a))\psi_{\F_q}(ua)\\
 &=\sum_{a\in\F_q}\psi_{\F_q}(ua)
   +\sum_{a\in\F_q}\eta(a)\psi_{\F_q}(ua)\\
 &=\sum_{a\in\F_q}\eta(a)\psi_{\F_q}(ua),
 \end{aligned}
\]
where the last equality follows from $u\ne0$ and
the orthogonality relation for additive characters.
Now substituting $b=ua$ gives
\[
 \sum_{a\in\F_q}\eta(a)\psi_{\F_q}(ua)
 =\eta(u)\sum_{b\in\F_q}\eta(b)\psi_{\F_q}(b)
 =\eta(u)G_q(\eta).
\]
Combining these equalities proves the formula.
\end{proof}

Gauss sums also give an expansion of the canonical additive
character in terms of multiplicative characters.
Applying the Fourier inversion formula
\eqref{prel:eq:Fourier-inversion} to the restriction of
$\psi_{\F_q}$ to $\F_q^*$ yields the following identity.

\begin{lemma}[{\cite[Lemma~2.3]{Feng}}]
\label{prel:lem:expansion}
For every $z\in\F_q^*$,
\[
 \psi_{\F_q}(z)
 =\frac{1}{q-1}
  \sum_{\chi\in\widehat{\F_q^*}}
  G_q(\chi^{-1})\chi(z).
\]
\end{lemma}

\subsection{Valuations of Gauss and Jacobi sums}
\label{prel:sec:valuation}
Let $q=p^h$ be a prime power.
To study the divisibility of character sums by $p$,
we fix an embedding of
$\mathbb Q(\zeta_{q-1},\zeta_p)$ into
$\overline{\mathbb Q}_p$
and regard the character sums as elements of
$\mathbb Q_p(\zeta_{q-1},\zeta_p)$,
where $\zeta_{q-1}$ is a primitive $(q-1)$st
root of unity. Let $\nu$ denote the valuation on this field
normalized by $\nu(p)=1$, and put $\nu(0)=+\infty$.
Then $\nu(ab)=\nu(a)+\nu(b)$ and $\nu(a+b)\ge\min\{\nu(a),\nu(b)\}$ with equality in the second relation if $\nu(a)\ne\nu(b)$.
Roots of unity and integers prime to $p$ have valuation zero.
For an integer $n$, our normalization gives $\nu(n)\ge h$ if and only if $q\mid n$. This equivalence will convert the valuation estimates below
into divisibility statements.

To state the valuation formula for Gauss sums,
we express multiplicative characters as powers of the
Teichm\"uller character.
Identify the residue field of the unramified extension
$\mathbb Q_p(\zeta_{q-1})$ with $\F_q$.
For $a\in\F_q^*$, define $\theta(a)$ to be the unique
$(q-1)$st root of unity reducing to $a$.
The character $\theta$ has order $q-1$, so every
multiplicative character of $\F_q^*$ can be written uniquely
as $\theta^{-k}$ with $0\le k\le q-2$. For $0\le k\le q-2$, write $ k=\sum_{i=0}^{h-1}k_i p^i$ with 
 $0\le k_i\le p-1$ and define $ s_p(k)=\sum_{i=0}^{h-1}k_i$.
We extend $s_p$ to all integers periodically with period $q-1$.
In particular, $s_p(0)=s_p(q-1)=0$.
Stickelberger's theorem expresses the valuation of
$G_q(\theta^{-k})$ in terms of this digit sum.

\begin{theorem}[Stickelberger~\cite{Stickelberger}]
\label{prel:thm:Stickelberger}
With these conventions, for every integer $k$, we have $\nu\bigl(G_q(\theta^{-k})\bigr)
  =\frac{s_p(k)}{p-1}$.
\end{theorem}

For multiplicative characters $\alpha,\beta\in\widehat{\F_q^*}$,
the Jacobi sum is defined by 
\[
  J_q(\alpha,\beta)
  =\sum_{a\in\F_q}\alpha(a)\beta(1-a).
\]
If $\alpha$, $\beta$, and $\alpha\beta$ are all nonprincipal,
then the Jacobi--Gauss identity gives
\[
  J_q(\alpha,\beta)
  =\frac{G_q(\alpha)G_q(\beta)}{G_q(\alpha\beta)}.
\]
See \cite[Chapter~5]{LidlNiederreiter}.
Combining this identity with Stickelberger's theorem,
we obtain, for integers $a,b$ with
$a,b,a+b\not\equiv0\pmod{q-1}$,
\begin{equation}\label{prelim:eq:jacobi-valuation}
  \nu\bigl(J_q(\theta^{-a},\theta^{-b})\bigr)
  =\frac{s_p(a)+s_p(b)-s_p(a+b)}{p-1}.
\end{equation}

\section{A common construction from the function $f$}
\label{sec:common}

This section develops a common algebraic framework
for the constructions in
Sections~\ref{sec:binary}--\ref{sec:odd-extension}.
We first define a function $g$ on $\F_{q^3}$
using additive characters and then use $g$ to define
a function $f$ on $\F_{q^3}\oplus\F_{q^3}$.
We show that integrality, together with two moment
identities, forces $f$ to take only the values
$0$ and $1$ outside the origin.
An additive character sum identity then yields
a Cameron--Liebler line class.
In Section~\ref{sec:odd-extension}, we retain the
definition of $f$ and show that the same argument
applies to a different choice of $g$.

\subsection{The function $f$ and its properties}
Let $q=p^h$ be a prime power satisfying $\gcd(3,q-1)=1$.
Thus the map $a\mapsto a^3$ permutes $\F_q$.
For $b\in\F_q$, we write $b^{\frac{1}{3}}$ for its unique cube root.
Throughout Sections~\ref{sec:common}--\ref{sec:odd-extension},
let $\Tr$ and $\Nm$ denote the relative trace
and norm from $\F_{q^3}$ to $\F_q$, respectively.
Define
\[
 \begin{aligned}
 W&=\{z\in\F_{q^3}:\Tr(z)=0\}
  \end{aligned}
\]
and
\[
  \begin{aligned}
 C&=\{\mu\in\F_{q^3}^*:\Nm(\mu)=1\}.
 \end{aligned}
\]
Then $|W|=q^2$, and $C$ is cyclic of order $q^2+q+1$.
Every nonzero $z\in W$ has a unique expression
\begin{equation}\label{common:eq:labels}
 z=a\xi,\qquad a\in\F_q^*,\quad
 \xi\in L:=\{\xi\in W:\Nm(\xi)=1\}.
\end{equation}
Indeed, take $a=\Nm(z)^{\frac{1}{3}}$, the unique cube root of $\Nm(z)$,
and set $\xi=\frac{z}{a}$. This unique representation gives $ (q-1)|L|=|W|-1=q^2-1$,
and hence $|L|=q+1$.

For each $r\in\F_{q^3}$, define the $\F_q$-linear map
$\phi_r:\F_{q^3}\to\F_{q^3}$ by
\[
 \phi_r(u)=r^{q^2}u^q-r^q u^{q^2}.
\]
The kernel and image of $\phi_r$ are given in the following lemma.

\begin{lemma}
\label{common:lem:linear-map}
For $r\ne0$, we have 
\[
 \ker\phi_r=r\F_q
 \]
 and
 \[
 \operatorname{im}\phi_r
 =\{s\in\F_{q^3}:\Tr(rs)=0\}.
\]
\end{lemma}

\begin{proof}
Dividing $\phi_r(u)=0$ by $r^{q+q^2}$ gives
$(\frac{u}{r})^q=(\frac{u}{r})^{q^2}$, which holds precisely when $\frac{u}{r}\in\F_q$.
Thus $\ker\phi_r=r\F_q$, and the image has $q^2$ elements.
Since $\Tr(v^q)=\Tr(v)$ for every $v\in\F_{q^3}$, we have
\[
 \Tr\bigl(r\phi_r(u)\bigr)
 =
 \Tr\left(r^{1+q^2}u^q
          -\bigl(r^{1+q^2}u^q\bigr)^q\right)
 =0.
\]
Hence
\[
 \operatorname{im}\phi_r
 \subseteq
 \{s\in\F_{q^3}:\Tr(rs)=0\}
 =r^{-1}W.
\]
Both sets have $q^2$ elements, so they are equal.
\end{proof}

Choose a nonempty subset $\mathcal A\subseteq\F_q^*$
satisfying $-\mathcal A=\mathcal A$. For $u\in\F_{q^3}$, define
\begin{equation}
\label{common:eq:g}
 g(u)=-\sum_{d\in\mathcal A}\psi_{\F_q}\bigl(d\Nm(u)\bigr).
\end{equation}
Then $g(0)=-|\mathcal A|$ and $g(\mu u)=g(u)$ for every
$\mu\in C$. Since $-\mathcal A=\mathcal A$, we also have
$\overline{g(u)}=g(u)$, so $g$ is real-valued. For $(r,s)\in\F_{q^3}\times\F_{q^3}$, define
\begin{equation}
\label{common:eq:f}
 f(r,s)=\frac1q
 \sum_{\substack{u\in\F_{q^3}\\ \phi_r(u)=s}}g(u),
\end{equation}
where an empty sum is zero. Since $g$ is real-valued, so is $f$. We next give some properties of $f$.

\begin{theorem}
\label{common:thm:f-properties}
The function $f$ has the following properties.
\begin{enumerate}
\renewcommand{\theenumi}{\roman{enumi}}
\renewcommand{\labelenumi}{(\theenumi)}

\item $f(0,0)=(q+1)|\mathcal A|$.

\item\label{common:item:vanishing} We have $f(r,0)=0$ for $r\ne0$ and
$f(0,s)=0$ for $s\ne0$.
Moreover, $f(r,s)=0$ whenever $\Tr(rs)\ne0$.

\item\label{common:item:invariance} Let $c\in\F_q^*$ and $\mu\in C$. For all $r,s\in\F_{q^3}$, we have
\begin{equation}
\label{common:eq:invariance1}
 \begin{aligned}
 f(cr,cs)&=f(r,s)
 \end{aligned}
 \end{equation}
 and
 \begin{equation}
 \label{common:eq:invariance2}
  \begin{aligned}
 f(\mu r,\mu^{-1}s)&=f(r,s).
 \end{aligned}
\end{equation}
Consequently, if $r\ne0$, then
\begin{equation}
\label{common:eq:normalization}
 f(r,s)=f(1,\frac{rs}{\Nm(r)^{\frac{2}{3}}}).
\end{equation}

\end{enumerate}
\end{theorem}

\begin{proof}
\textit{(i)}
When $(r,s)=(0,0)$, every $u\in\F_{q^3}$ satisfies
$\phi_0(u)=0$.
Thus
\[
 f(0,0)=\frac1q\sum_{u\in\F_{q^3}}g(u).
\]
Every nonzero element of $\F_q$ has exactly $q^2+q+1$
preimages under the norm map on $\F_{q^3}^*$.
Since every $d\in\mathcal A$ is nonzero,
the orthogonality relation for additive characters gives
\begin{equation}
\label{common:eq:gfirst}
 \begin{aligned}
 \sum_{u\in\F_{q^3}}g(u)
 &=
 -|\mathcal A|
 -(q^2+q+1)
 \sum_{d\in\mathcal A}\sum_{b\in\F_q^*}
 \psi_{\F_q}(db)\\
 &=
 -|\mathcal A|
 -(q^2+q+1)
 \sum_{d\in\mathcal A}\sum_{b\in\F_q^*}
 \psi_{\F_q}(b)\\
 &=
 -|\mathcal A|+(q^2+q+1)|\mathcal A|\\
 &=
 q(q+1)|\mathcal A|.
 \end{aligned}
\end{equation}
Consequently, $f(0,0)=(q+1)|\mathcal A|$.

\smallskip
\noindent
\textit{(ii)}
If $s\ne0$, the equation $\phi_0(u)=s$ has no solution,
so $f(0,s)=0$.
For $r\ne0$, Lemma~\ref{common:lem:linear-map} gives
$\ker\phi_r=r\F_q$. Hence
\[
 qf(r,0)
 =
 \sum_{\lambda\in\F_q}g(\lambda r)
 =
 -\sum_{d\in\mathcal A}\sum_{\lambda\in\F_q}
 \psi_{\F_q}\bigl(d\lambda^3\Nm(r)\bigr)
 =0.
\]
Indeed, cubing permutes $\F_q$, and $d\Nm(r)\ne0$,
so each inner sum is zero.

If $\Tr(rs)\ne0$, then $r\ne0$, and
Lemma~\ref{common:lem:linear-map} shows that $s$ is not
in $\operatorname{im}\phi_r$. Thus $f(r,s)=0$.

\smallskip
\noindent
\textit{(iii)}
For $c\in\F_q^*$, we have
$\phi_{cr}(u)=c\phi_r(u)$.
Thus the equations $\phi_{cr}(u)=cs$ and $\phi_r(u)=s$
have the same solutions, which proves \eqref{common:eq:invariance1}.

For $\mu\in C$, we have
\[
 \phi_{\mu r}(\mu u)
 =
 \mu^{q+q^2}\phi_r(u)
 =
 \mu^{-1}\phi_r(u).
\]
Consequently, $\phi_r(u)=s$ if and only if $\phi_{\mu r}(\mu u)=\mu^{-1}s$. Since $\mu\ne0$, the map $u\mapsto\mu u$ gives a bijection
between the solution sets of $\phi_r(u)=s$ and
$\phi_{\mu r}(v)=\mu^{-1}s$. Using $g(\mu u)=g(u)$, we obtain
\[
 \begin{aligned}
 f(\mu r,\mu^{-1}s)
 &=
 \frac1q
 \sum_{\substack{v\in\F_{q^3}\\
                  \phi_{\mu r}(v)=\mu^{-1}s}}g(v)\\
 &=
 \frac1q
 \sum_{\substack{u\in\F_{q^3}\\
                  \phi_r(u)=s}}g(\mu u)\\
 &=
 f(r,s).
 \end{aligned}
\]

Now suppose that $r\ne0$.
Put $c=\Nm(r)^{\frac{1}{3}}$ and $\mu=\frac{c}{r}$.
Then
\[
 \Nm(\mu)=\frac{\Nm(c)}{\Nm(r)}=\frac{c^3}{\Nm(r)}=1,
\]
so $\mu\in C$.
Applying the equalities \eqref{common:eq:invariance1} and \eqref{common:eq:invariance2}, we obtain
\[
 \begin{aligned}
 f(r,s)
 &=
 f(\mu r,\mu^{-1}s)
 =
 f\left(c,\frac{rs}{c}\right)
 =
 f\left(1,\frac{rs}{c^2}\right).
 \end{aligned}
\]
Since $c^2=\Nm(r)^{\frac{2}{3}}$, this proves
\eqref{common:eq:normalization}.
\end{proof}

The following proposition shows that if $f$ is integer-valued,
then $f(r,s)\in\{0,1\}$ whenever $(r,s)\ne(0,0)$.

\begin{proposition}\label{common:prop:boolean}
Suppose that $f(r,s)\in\mathbb Z$ for all $(r,s)\in\F_{q^3}\times\F_{q^3}$.
Then for $(r,s)\neq(0,0)$,  $f(r,s)\in\{0,1\}$.
\end{proposition}

\begin{proof}
We first compute the total sum and the sum of squares of $f$.
For each fixed $r,u$, the equation $\phi_r(u)=s$
determines exactly one value of $s$.
Therefore, by \eqref{common:eq:gfirst},
\begin{equation}
\label{common:eq:ffirst}
 \begin{aligned}
 \sum_{(r,s)\in\F_{q^3}\times\F_{q^3}}f(r,s)
 &=
 \frac1q
 \sum_{r\in\F_{q^3}}\sum_{u\in\F_{q^3}}g(u)\\
 &=
 q^2\sum_{u\in\F_{q^3}}g(u)\\
 &=
 q^3(q+1)|\mathcal A|.
 \end{aligned}
\end{equation}
To compute the sum of squares of $f$, we first expand
the square in \eqref{common:eq:f}:
\[
 \begin{aligned}
 f(r,s)^2
 &=
 \frac1{q^2}
 \left(
 \sum_{\substack{u\in\F_{q^3}\\\phi_r(u)=s}}g(u)
 \right)^2\\
 &=
 \frac1{q^2}
 \sum_{\substack{u,v\in\F_{q^3}\\
                  \phi_r(u)=s,\ \phi_r(v)=s}}
 g(u)g(v).
 \end{aligned}
\]
For fixed $r,u,v$, if $\phi_r(u)\ne\phi_r(v)$,
there is no $s$ satisfying both conditions.
If $\phi_r(u)=\phi_r(v)$, there is exactly one such $s$,
namely their common value.
Summing over $r$ and $s$, we obtain
\[
 \begin{aligned}
  \sum_{(r,s)\in\F_{q^3}\times\F_{q^3}}f(r,s)^2
 &=
 \frac1{q^2}
 \sum_{(r,s)\in\F_{q^3}\times\F_{q^3}}
 \sum_{\substack{u,v\in\F_{q^3}\\
                  \phi_r(u)=s,\ \phi_r(v)=s}}
 g(u)g(v)\\
 &=
 \frac1{q^2}
 \sum_{r\in\F_{q^3}}
 \sum_{\substack{u,v\in\F_{q^3}\\
                  \phi_r(u)=\phi_r(v)}}
 g(u)g(v)\\
 &=
 \frac1{q^2}
 \sum_{u,v\in\F_{q^3}}g(u)g(v)
 \#\{r\in\F_{q^3}:\phi_r(u)=\phi_r(v)\}.
 \end{aligned}
\]

We now count the values of $r$ satisfying
$\phi_r(u)=\phi_r(v)$ for each pair $(u,v)$.
If $u=v$, this equality holds for every $r\in\F_{q^3}$,
giving $q^3$ choices.
If $u\ne v$, the equation $\phi_r(u)=\phi_r(v)$ is
equivalent to $\phi_r(u-v)=0$ by the linearity of $\phi_r$.
Dividing this equation by $(u-v)^{q+q^2}$ gives $ \left(\frac{r}{u-v}\right)^{q^2}= \left(\frac{r}{u-v}\right)^q$. This is equivalent to $\frac{r}{u-v}\in\F_q$, giving exactly
$q$ choices of $r$.
Separating the terms with $u=v$ from those with $u\ne v$,
we obtain
\begin{equation}
\label{common:eq:fsecond-reduction}
 \begin{aligned}
 \sum_{(r,s)\in\F_{q^3}\times\F_{q^3}}f(r,s)^2
 &=
 q\sum_{u\in\F_{q^3}}g(u)^2
 +\frac1q
 \sum_{\substack{u,v\in\F_{q^3}\\u\ne v}}g(u)g(v)\\
 &=
 q\sum_{u\in\F_{q^3}}g(u)^2
 +\frac1q
 \left[
 \left(\sum_{u\in\F_{q^3}}g(u)\right)^2
 -\sum_{u\in\F_{q^3}}g(u)^2
 \right]\\
 &=
 \frac{q^2-1}{q}\sum_{u\in\F_{q^3}}g(u)^2
 +\frac1q
 \left(\sum_{u\in\F_{q^3}}g(u)\right)^2.
 \end{aligned}
\end{equation}
The sum $\sum_{u\in\F_{q^3}}g(u)$ was evaluated
in \eqref{common:eq:gfirst}.
It remains to compute $\sum_{u\in\F_{q^3}}g(u)^2$.
By the definition of $g$, we obtain
\[
 \begin{aligned}
 g(u)^2
 &=
 \left(
 -\sum_{d\in\mathcal A}
 \psi_{\F_q}\bigl(d\Nm(u)\bigr)
 \right)^2\\
 &=
 \sum_{d,e\in\mathcal A}
 \psi_{\F_q}\bigl(d\Nm(u)\bigr)
 \psi_{\F_q}\bigl(e\Nm(u)\bigr)\\
 &=
 \sum_{d,e\in\mathcal A}
 \psi_{\F_q}\bigl((d+e)\Nm(u)\bigr).
 \end{aligned}
\]
Since $g(0)=-|\mathcal A|$ and every nonzero element
of $\F_q$ has exactly $q^2+q+1$ preimages under the
norm map on $\F_{q^3}^*$, we obtain
\begin{equation}
\label{common:eq:gsecond}
 \begin{aligned}
 \sum_{u\in\F_{q^3}}g(u)^2
 &=
 g(0)^2+\sum_{u\in\F_{q^3}^*}g(u)^2\\
 &=
 |\mathcal A|^2
 +\sum_{d,e\in\mathcal A}\sum_{u\in\F_{q^3}^*}
 \psi_{\F_q}\bigl((d+e)\Nm(u)\bigr)\\
 &=
 |\mathcal A|^2
 +(q^2+q+1)
 \sum_{d,e\in\mathcal A}\sum_{b\in\F_q^*}
 \psi_{\F_q}\bigl(b(d+e)\bigr)\\
 &=
 |\mathcal A|^2
 +(q^2+q+1)
 \Bigl(
 |\mathcal A|(q-1)
 -\bigl(|\mathcal A|^2-|\mathcal A|\bigr)
 \Bigr)\\
 &=
 -(q^2+q)|\mathcal A|^2
 +q(q^2+q+1)|\mathcal A|.
 \end{aligned}
\end{equation}
Indeed, $-\mathcal A=\mathcal A$ implies that for each
$d\in\mathcal A$, there is exactly one $e\in\mathcal A$
with $d+e=0$, namely $e=-d$.
Thus there are $|\mathcal A|$ such ordered pairs, and the
inner sum over $b$ equals $q-1$ for each of them.
For the remaining $|\mathcal A|^2-|\mathcal A|$ ordered
pairs, $d+e\ne0$, so the inner sum is $-1$ by the orthogonality relation for additive characters.

Substituting \eqref{common:eq:gfirst} and
\eqref{common:eq:gsecond} into
\eqref{common:eq:fsecond-reduction} gives
\begin{equation}
\label{common:eq:fsecond}
  \sum_{(r,s)\in\F_{q^3}\times\F_{q^3}}f(r,s)^2
 =
 (q+1)^2|\mathcal A|^2
 +(q^3-1)(q+1)|\mathcal A|.
\end{equation}
Since $f(0,0)=(q+1)|\mathcal A|$, subtracting the
contribution at $(0,0)$ from
\eqref{common:eq:ffirst} and \eqref{common:eq:fsecond} gives
\[
 \sum_{(r,s)\ne(0,0)}
 f(r,s)\bigl(f(r,s)-1\bigr)=0.
\]
For every integer $n$, we have $n(n-1)\ge0$, with equality
precisely when $n\in\{0,1\}$.
Since $f$ is integer-valued, every summand above is nonnegative.
Their sum is zero, so each summand vanishes.
Hence $f(r,s)\in\{0,1\}$ whenever $(r,s)\ne(0,0)$.
\end{proof}
\subsection{From the function $f$ to Cameron--Liebler line classes}
Let $V=\F_{q^3}\oplus\F_{q^3}$ and define $Q(r,s)=\Tr(rs)$. Since the trace pairing is nondegenerate, we may choose dual
$\F_q$-bases of the two copies of $\F_{q^3}$ so that $ Q(r,s)=r_1s_1+r_2s_2+r_3s_3$,
where $r_i$ and $s_i$ are the coordinates of $r$ and $s$
with respect to these bases.
For $(r,s)\ne(0,0)$, let $\langle(r,s)\rangle_{\F_q}$
denote the one-dimensional $\F_q$-subspace spanned by $(r,s)$.
Then
\[
 \Q=\{\langle(r,s)\rangle_{\F_q}:
          (r,s)\ne(0,0),\ Q(r,s)=0\}
\]
is a model of the Klein quadric $Q^+(5,q)$. The polar form associated with $Q$ is given by
\[
\begin{aligned}
 B\bigl((\alpha,\beta),(r,s)\bigr)
 &=Q(\alpha+r,\beta+s)
   -Q(\alpha,\beta)-Q(r,s)\\
 &=\Tr(\alpha s+\beta r).
\end{aligned}
\]
This formula holds in both odd and even
characteristic. Since $\psi_{\F_q}(\Tr(z))=\psi_{\F_{q^3}}(z)$,
the additive character associated with $(\alpha,\beta)\in V$ is
\[
 (r,s)\longmapsto
 \psi_{\F_q}\bigl(B((\alpha,\beta),(r,s))\bigr)
 =\psi_{\F_{q^3}}(\alpha s+\beta r).
\]

The Klein correspondence is a bijection between the lines of
$\mathrm{PG}(3,q)$ and the points of $\Q$.
Under this correspondence, a point set $\mathcal M\subseteq\Q$
determines a line set $\mathcal L$ in $\mathrm{PG}(3,q)$.
The following character criterion determines when
$\mathcal L$ is a Cameron--Liebler line class.

\begin{proposition}[{\cite[Result~2.2]{Feng}}]
\label{prel:prop:CL}
Let $\mathcal M\subseteq\Q$, let $D=\{v\in V\setminus\{0\}:
           \langle v\rangle_{\F_q}\in\mathcal M\}$,
and let $\mathcal L$ be the inverse Klein image of $\mathcal M$.
For an integer $x$ with $1\le x\le\frac{q^2+1}{2}$,
the set $\mathcal L$ is a Cameron--Liebler line class
with parameter $x$ if and only if $|D|=(q^3-1)x$ and, for every $(\alpha,\beta)\in V\setminus\{(0,0)\}$,
\[
 \sum_{(r,s)\in D}\psi_{\F_{q^3}}(\alpha s+\beta r)
 =
 \begin{cases}
 q^3-x,&(\alpha,\beta)\in D,\\
 -x,&(\alpha,\beta)\notin D.
 \end{cases}
\]
\end{proposition}
We now use the function $f$ defined in \eqref{common:eq:f}
to construct a point set to which this criterion applies.
Assume that $f(r,s)\in\mathbb Z$ for all $r,s\in\F_{q^3}$.
By Proposition~\ref{common:prop:boolean},
$f(r,s)\in\{0,1\}$ whenever $(r,s)\ne(0,0)$.
Define
\[
 D=\{(r,s)\in V\setminus\{(0,0)\}:f(r,s)=1\},
\]
and
\[
 \mathcal M=\{\langle(r,s)\rangle_{\F_q}:(r,s)\in D\}.
\]
By Theorem~\ref{common:thm:f-properties}(ii),
$\mathcal M\subseteq\mathcal Q$. Theorem~\ref{common:thm:f-properties}(iii) shows that $D$ consists of all nonzero vector
representatives of the points of $\mathcal M$. Let $\mathcal L$ be the line set corresponding to $\mathcal M$
under the Klein correspondence.
To express $D$ and $\mathcal M$ in terms of the values $f(1,z)$, put
\begin{equation}\label{common:eq:S}
  S=\{z\in W\setminus\{0\}:f(1,z)=1\}.
\end{equation}
For $(r,s)\in D$, Theorem~\ref{common:thm:f-properties}(ii)
gives $r,s\ne0$ and $\Tr(rs)=0$.
Put $c=\Nm(r)^{\frac{1}{3}}\in\F_q^*$, $\mu=\frac{r}{c}$, and $z=\frac{rs}{c^2}$.
Then $\mu\in C$, $z\in W\setminus\{0\}$, and
$(r,s)=(c\mu,c\mu^{-1}z)$.
By \eqref{common:eq:normalization},
$f(1,z)=f(r,s)=1$, so $z\in S$.
Conversely, for $c\in\F_q^*,\ \mu\in C,\ z\in S$,
Theorem~\ref{common:thm:f-properties}(iii) gives $f(c\mu,c\mu^{-1}z)=f(1,z)=1$.
Consequently,
\begin{equation}\label{common:eq:MD1}
 \mathcal M=\{\langle(\mu,\mu^{-1}z)\rangle_{\F_q}:
       \mu\in C,\ z\in S\},
\end{equation}
and
\begin{equation}\label{common:eq:MD2}
  D=\{(c\mu,c\mu^{-1}z): c\in\F_q^*,\ \mu\in C,\ z\in S\}.
\end{equation}
Distinct pairs $(\mu,z)\in C\times S$ determine distinct
points of $\mathcal M$.
Indeed, if
$\langle(\mu,\mu^{-1}z)\rangle_{\F_q}
=\langle(\mu',\mu'^{-1}z')\rangle_{\F_q}$,
then $(\mu',\mu'^{-1}z')=c(\mu,\mu^{-1}z)$
for some $c\in\F_q^*$.
Taking norms in $\mu'=c\mu$ gives $c^3=1$.
Since $\gcd(3,q-1)=1$, we have $c=1$, and hence
$\mu'=\mu$ and $z'=z$.
Therefore, $|\mathcal M|=(q^2+q+1)|S|$ and $|D|=(q-1)|\mathcal M|=(q^3-1)|S|$.

We now apply Proposition~\ref{prel:prop:CL} to show that
the line set $\mathcal L$ constructed above is a
Cameron--Liebler line class.
\begin{theorem}\label{common:thm:CL}
Let $\mathcal A\subseteq\F_q^*$ satisfy
$-\mathcal A=\mathcal A$ and $0<|\mathcal A|\le\frac{q-1}{2}$,
and let $f$ be defined by \eqref{common:eq:f}.
Let $S$ be defined by \eqref{common:eq:S}, and let
$\mathcal L$ be the line set corresponding to
$\mathcal M$ in \eqref{common:eq:MD1}
under the Klein correspondence.
Suppose that $f(r,s)\in\mathbb Z$ for all $r,s\in\F_{q^3}$.
Then $\mathcal L$ is a Cameron--Liebler line class
with parameter $x=(q+1)|\mathcal A|$ and is invariant
under a cyclic group of collineations of $\mathrm{PG}(3,q)$
of order $q^2+q+1$.
Moreover, for each $\xi\in L$, exactly $|\mathcal A|$
elements $a\in\F_q^*$ satisfy $a\xi\in S$.
In particular, $|S|=x$.
\end{theorem}
\begin{proof}
We first establish a character sum identity for $f$.
For $\alpha,r,u\in\F_{q^3}$, invariance of the trace
under the Frobenius map gives
$\Tr(\alpha r^{q^2}u^q)=\Tr(\alpha^qru^{q^2})$
and
$\Tr(\alpha r^qu^{q^2})=\Tr(\alpha^{q^2}ru^q)$.
Subtracting, we obtain
\begin{equation}\label{common:eq:adjoint}
 \Tr\bigl(\alpha\phi_r(u)\bigr)
 =-\Tr\bigl(r\phi_\alpha(u)\bigr).
\end{equation}
For every $(\alpha,\beta)\in V$, the definition of $f$
and \eqref{common:eq:adjoint} give
\begin{align}
 &\phantom{={}}
  \sum_{(r,s)\in\F_{q^3}\times\F_{q^3}}
 f(r,s)\psi_{\F_{q^3}}(\alpha s+\beta r)
 \notag\\
 &=
 \frac1q\sum_{r,s\in\F_{q^3}}
 \sum_{\substack{u\in\F_{q^3}\\\phi_r(u)=s}}
 g(u)\psi_{\F_{q^3}}(\alpha s+\beta r)
 \notag\\
 &=
 \frac1q\sum_{u\in\F_{q^3}}g(u)
 \sum_{r\in\F_{q^3}}
 \psi_{\F_{q^3}}\bigl(\alpha\phi_r(u)+\beta r\bigr)
 \notag\\
 &=
 \frac1q\sum_{u\in\F_{q^3}}g(u)
 \sum_{r\in\F_{q^3}}
 \psi_{\F_{q^3}}\bigl(r(\beta-\phi_\alpha(u))\bigr)
 \notag\\
 &=
 q^2\sum_{\substack{u\in\F_{q^3}\\\phi_\alpha(u)=\beta}}
 g(u)
 \notag\\
 &=q^3f(\alpha,\beta).
 \label{common:eq:character}
\end{align}
Here the orthogonality relation for additive characters gives
\[
 \sum_{r\in\F_{q^3}}
 \psi_{\F_{q^3}}\bigl(r(\beta-\phi_\alpha(u))\bigr)
 =
 \begin{cases}
 q^3,&\phi_\alpha(u)=\beta,\\
 0,&\phi_\alpha(u)\ne\beta.
 \end{cases}
\]
By Proposition~\ref{common:prop:boolean}, the definition of $D$,
and Theorem~\ref{common:thm:f-properties}(i), we have
\[
 f=\ind_D+(q+1)|\mathcal A|\ind_{\{(0,0)\}}.
\]
Here $\mathbf1_D$ and $\mathbf1_{\{(0,0)\}}$ denote
the indicator functions of $D$ and $\{(0,0)\}$, respectively.
Substituting into \eqref{common:eq:character} yields
\[
 \sum_{(r,s)\in D}\psi_{\F_{q^3}}(\alpha s+\beta r)
 =q^3f(\alpha,\beta)-(q+1)|\mathcal A|.
\]
Taking $(\alpha,\beta)=(0,0)$ and using
$f(0,0)=(q+1)|\mathcal A|$, we obtain $|D|=(q^3-1)(q+1)|\mathcal A|$.
For $(\alpha,\beta)\ne(0,0)$, it gives
\[
 \sum_{(r,s)\in D}\psi_{\F_{q^3}}(\alpha s+\beta r)
 =
 \begin{cases}
 q^3-(q+1)|\mathcal A|,&(\alpha,\beta)\in D,\\
 -(q+1)|\mathcal A|,&(\alpha,\beta)\notin D.
 \end{cases}
\]
Since $ 1\le(q+1)|\mathcal A|\le\frac{q^2-1}{2}$,
Proposition~\ref{prel:prop:CL} shows that $\mathcal L$
is a Cameron--Liebler line class with parameter
$x=(q+1)|\mathcal A|$.

We next show that, for each $\xi\in L$, exactly $|\mathcal A|$
elements $a\in\F_q^*$ satisfy $a\xi\in S$.
Fix $\xi\in L$.
By Lemma~\ref{common:lem:linear-map}, we may choose
$t_\xi\in\F_{q^3}$ such that $\phi_1(t_\xi)=\xi$.
Since $\xi\ne0$, we have $t_\xi\notin\F_q$.
For each $a\in\F_q^*$, the $\F_q$-linearity
of $\phi_1$ and $\ker\phi_1=\F_q$ show that
the solutions of $\phi_1(u)=a\xi$ are exactly
$u=a(t_\xi+\lambda)$ with $\lambda\in\F_q$.
By the definitions of $f$ and $g$,
\begin{equation}\label{common:eq:representatives}
  f(1,a\xi)
  =-\frac1q\sum_{d\in\mathcal A}\sum_{\lambda\in\F_q}
    \psi_{\F_q}\bigl(a^3d\Nm(t_\xi+\lambda)\bigr).
\end{equation}
Summing \eqref{common:eq:representatives} over
$a\in\F_q^*$, we obtain
\[
\begin{aligned}
 \sum_{a\in\F_q^*}f(1,a\xi)
 &=-\frac1q
   \sum_{d\in\mathcal A}\sum_{\lambda\in\F_q}
   \sum_{a\in\F_q^*}
   \psi_{\F_q}\bigl(a^3d\Nm(t_\xi+\lambda)\bigr)\\
 &=-\frac1q
   \sum_{d\in\mathcal A}\sum_{\lambda\in\F_q}(-1)\\
 &=|\mathcal A|.
\end{aligned}
\]
Here the second equality follows from the orthogonality
relation for additive characters, since cubing permutes
$\F_q^*$ and $d\Nm(t_\xi+\lambda)\ne0$ for every
$d\in\mathcal A$ and $\lambda\in\F_q$. By Proposition~\ref{common:prop:boolean},
each $f(1,a\xi)$ is either zero or one.
Thus exactly $|\mathcal A|$ elements $a\in\F_q^*$
satisfy $a\xi\in S$.
By the unique representation in \eqref{common:eq:labels}
and $|L|=q+1$, we conclude that
$|S|=(q+1)|\mathcal A|=x$.

Finally, for each $\nu\in C$, consider the $\F_q$-linear map $ \sigma_\nu:(r,s)\longmapsto(\nu r,\nu^{-1}s)$. These maps preserve $Q$ and, by
Theorem~\ref{common:thm:f-properties}(\ref{common:item:invariance}), preserve $\mathcal M$.
Since $\sigma_\nu\sigma_\mu=\sigma_{\nu\mu}$,
they form a cyclic group isomorphic to $C$.
Suppose that $\sigma_\nu$ fixes every point
of $\Q$.
In particular, it fixes
$\langle(1,0)\rangle_{\F_q}$.
Thus $\nu\in C\cap\F_q^*$.
Since $\Nm(\nu)=\nu^3=1$ and cubing permutes
$\F_q$, we have $\nu=1$.
Hence the induced group on $\Q$ is cyclic
of order $q^2+q+1$. This order is odd, so the group preserves each of the two
families of generators of $\Q$.
Under the Klein correspondence, these two families correspond
to the points and planes of $\mathrm{PG}(3,q)$, respectively.
Projective automorphisms of $\Q$ preserving both families
therefore induce collineations of $\mathrm{PG}(3,q)$;
see \cite{Hirschfeld}.
Thus our group induces a cyclic group of collineations of
$\mathrm{PG}(3,q)$ of order $q^2+q+1$ preserving $\mathcal L$.
\end{proof}

\section{The construction in characteristic $2$}
\label{sec:binary}

Let $q=2^h$, where $h>1$ is an odd integer.
Then $\gcd(3,q-1)=1$, so cubing permutes $\F_q$.
We use the notation of Section~\ref{sec:common}.
Write $\tr=\Tr_{\F_q/\F_2}$, so that
$\psi_{\F_q}(b)=(-1)^{\tr(b)}$, and put
\[
  H=\{t\in\F_q:\tr(t)=0\}
\]
and  $H^*=H\setminus\{0\}$. Since $h$ is odd, $\tr(1)=1$.
Thus $\tr$ is a nonzero $\F_2$-linear map,
and $H$ has dimension $h-1$ over $\F_2$ and size $\frac{q}{2}$.
In the construction of Section~\ref{sec:common}, take
\begin{equation}\label{p2:eq:A}
  \mathcal A=\mathcal A_2:=\{t^3:t\in H^*\}.
\end{equation}
Since cubing permutes $\F_q$, we have
$|\mathcal A_2|=|H^*|=\frac{q-2}{2}$.
Also, $-\mathcal A_2=\mathcal A_2$ in characteristic $2$.
The corresponding function $g$ is
\[
  g(u)=-\sum_{t\in H^*}
  \psi_{\F_q}\bigl(t^3\Nm(u)\bigr),
\]
and $f$ is defined by \eqref{common:eq:f}.

We show that $f$ is integer-valued.
By Theorem~\ref{common:thm:f-properties},
\eqref{common:eq:normalization}, and
\eqref{common:eq:labels}, it suffices to consider
$f(1,a\xi)$ for $a\in\F_q^*$ and $\xi\in L$.
Fix such $a$ and $\xi$.
Since $\Tr(\xi)=0$, we have
$\phi_1(\xi)=\xi^q+\xi^{q^2}=\xi$.
By the $\F_q$-linearity of $\phi_1$ and
$\ker\phi_1=\F_q$, the solutions of $\phi_1(u)=a\xi$
are exactly $u=a(\xi+\lambda)$ with $\lambda\in\F_q$.
Substituting into the definition of $f$ and then making
the change of variable $v=t\lambda$ for each $t\in H^*$ gives
\begin{equation}\label{p2:eq:f-expansion}
\begin{aligned}
  f(1,a\xi)
  &=-\frac1q
    \sum_{t\in H^*}\sum_{\lambda\in\F_q}
    \psi_{\F_q}\bigl(a^3t^3\Nm(\xi+\lambda)\bigr)\\
  &=-\frac1q
    \sum_{t\in H^*}\sum_{v\in\F_q}
    \psi_{\F_q}\bigl(a^3\Nm(t\xi+v)\bigr).
\end{aligned}
\end{equation}
The contribution from $t=0$ is zero.
Indeed, since $a\ne0$ and cubing permutes $\F_q$,
the orthogonality relation for additive characters gives
\[
  \sum_{v\in\F_q}\psi_{\F_q}\bigl(a^3\Nm(v)\bigr)
  =\sum_{v\in\F_q}\psi_{\F_q}(a^3v^3)
  =\sum_{b\in\F_q}\psi_{\F_q}(b)
  =0.
\]
We may therefore extend the sum over $H^*$ in
\eqref{p2:eq:f-expansion} to a sum over $H$.
For $\xi\in L$ and $a\in\F_q^*$, define
\begin{equation}\label{p2:eq:theta}
  \Theta_\xi(a)
  =\sum_{t\in H}\sum_{v\in\F_q}
    \psi_{\F_q}\bigl(a^3\Nm(t\xi+v)\bigr).
\end{equation}
Then
\begin{equation}\label{p2:eq:fTheta}
  f(1,a\xi)=-\frac{\Theta_\xi(a)}q.
\end{equation}
Each summand in $\Theta_\xi(a)$ is $1$ or $-1$,
so $\Theta_\xi(a)$ is an integer.
It remains to prove that $q\mid\Theta_\xi(a)$.

Put $c_\xi=\Tr(\xi^{q+1})$.
Since $\Tr(\xi)=0$ and $\Nm(\xi)=1$, expanding the norm gives
\[
 \Nm(t\xi+v)=v^3+c_\xi t^2v+t^3
\]
for $t\in H$ and $v\in\F_q$. Choose an $\F_2$-basis $e_1,\ldots,e_{h-1}$ of $H$
and extend it to a basis $e_1,\ldots,e_h$ of $\F_q$.
Write
\[
 t=\sum_{i=1}^{h-1}x_i e_i,\qquad
 v=\sum_{i=1}^{h}y_i e_i,
 \qquad x_i,y_i\in\F_2.
\]
Squaring is $\F_2$-linear, so $t^2$ and $v^2$ are
linear in these coordinates. Hence
$v^3=v\cdot v^2$, $t^2v$, and $t^3=t\cdot t^2$
have total degree at most two.
Multiplication by $a^3$ and the absolute trace are
also $\F_2$-linear, so $\tr(a^3\Nm(t\xi+v))$
has total degree at most two in the $2h-1$ coordinates.
Applying Lemma~\ref{p2:lem:quadratic} with $n=2h-1$
gives
\begin{equation}\label{p2:eq:div}
 q\mid\Theta_\xi(a)
 \qquad(\xi\in L,\ a\in\F_q^*).
\end{equation}

By \eqref{p2:eq:fTheta} and \eqref{p2:eq:div},
$f(1,a\xi)\in\mathbb Z$ for every $a\in\F_q^*$ and $\xi\in L$.
Hence $f$ is integer-valued, and
Proposition~\ref{common:prop:boolean} gives
$f(r,s)\in\{0,1\}$ whenever $(r,s)\ne(0,0)$.
By \eqref{p2:eq:fTheta}, we have $f(1,a\xi)=1$
if and only if $\Theta_\xi(a)=-q$.
We can therefore state the construction as follows.
\begin{theorem}\label{p2:thm:binary}
Let $q=2^h$, where $h>1$ is odd, and let
$\Theta_\xi(a)$ be defined by \eqref{p2:eq:theta}.
Put
\[
  S=\{a\xi:\xi\in L,\ a\in\F_q^*,\ \Theta_\xi(a)=-q\},
\]
and
\[
  \mathcal M
  =\{\langle(\mu,\mu^{-1}z)\rangle_{\F_q}:
      \mu\in C,\ z\in S\}.
\]
Let $\mathcal L$ be the line set corresponding to
$\mathcal M$ under the Klein correspondence.
Then $\mathcal L$ is a Cameron--Liebler line class
in $\mathrm{PG}(3,q)$ with parameter
$x=\frac{(q-2)(q+1)}{2}$ and is invariant under a cyclic group
of collineations of $\mathrm{PG}(3,q)$
of order $q^2+q+1$.
\end{theorem}

\begin{proof}
For $\mathcal A=\mathcal A_2$ defined in \eqref{p2:eq:A},
the preceding calculations show that the corresponding
function $f$ is integer-valued and that
$S=\{z\in W\setminus\{0\}:f(1,z)=1\}$.
Since $|\mathcal A_2|=\frac{q-2}{2}$,
the result follows from Theorem~\ref{common:thm:CL}.
\end{proof}

\begin{remark}
For $q=32$, this construction gives a Cameron--Liebler
line class with parameter $x=495$.
For $q=8$, it gives a line class with parameter $x=27$.
This parameter pair is also covered by the family
constructed by Feng et al. \cite{Feng}, which has
parameter $\frac{(q+1)^2}{3}$.
\end{remark}

\section{The construction in characteristic $3$}
\label{sec:ternary}

Let $q=3^h$, where $h>1$ is an odd integer.
Then $\gcd(3,q-1)=1$, so cubing permutes $\F_q$.
We use the notation of Section~\ref{sec:common}.
Write $\tr=\Tr_{\F_q/\F_3}$, so that
$\psi_{\F_q}(b)=\zeta_3^{\tr(b)}$.
Let $\eta$ denote the quadratic multiplicative character of $\F_q^*$,
extended by $\eta(0)=0$.
In the construction of Section~\ref{sec:common}, take
\begin{equation}\label{p3:eq:A}
  \mathcal A=\mathcal A_3
  :=\{y\in\F_q^*:\eta(y^2+1)=1\}.
\end{equation}
Since $q\equiv3\pmod4$, we have $\eta(-1)=-1$,
and hence $y^2+1\ne0$ for every $y\in\F_q$.
Clearly, $-\mathcal A_3=\mathcal A_3$.
The standard quadratic character sum evaluation gives
$\sum_{y\in\F_q}\eta(y^2+1)=-1$;
see \cite[Chapter~5]{LidlNiederreiter}.
Therefore,
\[
  |\mathcal A_3|
  =\frac12\sum_{y\in\F_q^*}\bigl(1+\eta(y^2+1)\bigr)
  =\frac12\bigl((q-1)+(-1-1)\bigr)
  =\frac{q-3}{2}.
\]

Let $g$ and $f$ be the functions defined by
\eqref{common:eq:g} and \eqref{common:eq:f}
with $\mathcal A=\mathcal A_3$.
We show that $f$ is integer-valued.
By Theorem~\ref{common:thm:f-properties},
\eqref{common:eq:normalization}, and
\eqref{common:eq:labels}, it suffices to consider
$f(1,a\xi)$ with $a\in\F_q^*$ and $\xi\in L$.
For each $\xi\in L$, Lemma~\ref{common:lem:linear-map}
allows us to choose $t_\xi\in\F_{q^3}$ such that
$\phi_1(t_\xi)=\xi$.
Since $\xi\ne0$, we have $t_\xi\notin\F_q$.
By the $\F_q$-linearity of $\phi_1$ and $\ker\phi_1=\F_q$,
the solutions of $\phi_1(u)=a\xi$ are exactly
$u=a(t_\xi+\lambda)$ with $\lambda\in\F_q$.
Thus
\[
\begin{aligned}
  f(1,a\xi)
  &=\frac1q\sum_{\lambda\in\F_q}
    g\bigl(a(t_\xi+\lambda)\bigr)\\
  &=-\frac1q
    \sum_{y\in\mathcal A_3}\sum_{\lambda\in\F_q}
    \psi_{\F_q}\bigl(a^3y\Nm(t_\xi+\lambda)\bigr).
\end{aligned}
\]
For $t\in\F_{q^3}\setminus\F_q$ and $b\in\F_q^*$, define
\[
  K(t,b)
  =\sum_{y\in\mathcal A_3}\sum_{\lambda\in\F_q}
    \psi_{\F_q}\bigl(by\Nm(t+\lambda)\bigr).
\]
Then for $a\in\F_q^*$ and $\xi\in L$, we have
\begin{equation}\label{p3:eq:fK}
  f(1,a\xi)=-\frac{K(t_\xi,a^3)}q.
\end{equation}

We first show that $K(t,b)$ is an integer.
Put $Y=\{y\in\mathcal A_3:\eta(y)=1\}$.
Since $-\mathcal A_3=\mathcal A_3$ and $\eta(-1)=-1$,
exactly one element of each pair $\{y,-y\}\subseteq\mathcal A_3$
belongs to $Y$.
Hence $\mathcal A_3=Y\mathbin{\dot\cup}(-Y)$ and
$|Y|=\frac{q-3}{4}$.
For every $d\in\F_q$,
\begin{equation}\label{p3:eq:pair}
  \psi_{\F_q}(d)+\psi_{\F_q}(-d)
  =
  \begin{cases}
    2,&\tr(d)=0,\\
    -1,&\tr(d)\ne0.
  \end{cases}
\end{equation}
Pairing the terms indexed by $y$ and $-y$ gives
\[
  K(t,b)
  =\sum_{y\in Y}\sum_{\lambda\in\F_q}
  \left(
    \psi_{\F_q}\bigl(by\Nm(t+\lambda)\bigr)
    +\psi_{\F_q}\bigl(-by\Nm(t+\lambda)\bigr)
  \right)
  \in\mathbb Z.
\]
In view of \eqref{p3:eq:fK}, the following divisibility
result will establish the integrality of $f$.

\begin{lemma}\label{p3:lem:divisibility}
For every $t\in\F_{q^3}\setminus\F_q$ and $b\in\F_q^*$,
we have $q\mid K(t,b)$.
\end{lemma}

\begin{proof}
Fix $t\in\F_{q^3}\setminus\F_q$.
For $a\in\F_q^*$, put
\[
  \Phi(a)
  =\sum_{\lambda\in\F_q}
    \psi_{\F_q}\bigl(a\Nm(t+\lambda)\bigr).
\]
Then $K(t,b)=\sum_{y\in\mathcal A_3}\Phi(by)$.
We first evaluate $\Phi(a)$.
Put $\alpha=\Tr(t)$, $\beta=\Tr(t^{q+1})$,
and $\gamma=\Nm(t)$.
For a given $\lambda\in\F_q$, expanding the norm gives
\[
  \Nm(t+\lambda)
  =\lambda^3+\alpha\lambda^2+\beta\lambda+\gamma.
\]
Since $\tr(x^3)=\tr(x)$ for every $x\in\F_q$, we have
\[
  \psi_{\F_q}(a\lambda^3)
  =\psi_{\F_q}\bigl((a^{\frac{1}{3}}\lambda)^3\bigr)
  =\psi_{\F_q}(a^{\frac{1}{3}}\lambda).
\]

Suppose first that $\alpha=0$.
Then
\[
  \Phi(a)
  =\psi_{\F_q}(a\gamma)
   \sum_{\lambda\in\F_q}
   \psi_{\F_q}\bigl((a^{\frac{1}{3}}+a\beta)\lambda\bigr).
\]
If $a^{\frac{1}{3}}+a\beta\ne0$, the orthogonality relation
for additive characters gives $\Phi(a)=0$.
Similarly, we also have $\Phi(-a)=0$.
If $a^{\frac{1}{3}}+a\beta=0$, then
\[
  \Phi(a)+\Phi(-a)
  =q\bigl(\psi_{\F_q}(a\gamma)+\psi_{\F_q}(-a\gamma)\bigr)
  \in q\mathbb Z
\]
by \eqref{p3:eq:pair}.
Thus $\Phi(a)+\Phi(-a)\in q\mathbb Z$ for every $a\in\F_q^*$.
Using $\mathcal A_3=Y\mathbin{\dot\cup}(-Y)$, we obtain
\[
  K(t,b)
  =\sum_{y\in Y}\bigl(\Phi(by)+\Phi(-by)\bigr)
  \in q\mathbb Z.
\]
This proves the result when $\alpha=0$.

Assume henceforth that $\alpha\ne0$. Let $T=\{c\in\F_q^*:\eta(c)=1\}$ be the subgroup of squares.
Then $|T|=\frac{q-1}{2}$, $Y\subseteq T$, and
$\F_q^*=T\mathbin{\dot\cup}(-T)$.
For every $b\in\F_q^*$, the sets $bT$ and $-bT$
also partition $\F_q^*$, so
\begin{equation}\label{p3:eq:Phi-sum}
\begin{aligned}
  \sum_{c\in T}\bigl(\Phi(bc)+\Phi(-bc)\bigr)
  &=\sum_{a\in\F_q^*}\Phi(a)\\
  &=\sum_{\lambda\in\F_q}\sum_{a\in\F_q^*}
    \psi_{\F_q}\bigl(a\Nm(t+\lambda)\bigr)\\
  &=-q.
\end{aligned}
\end{equation}
The last equality follows from the orthogonality relation
for additive characters, since $\Nm(t+\lambda)\ne0$
for every $\lambda\in\F_q$.

To rewrite $K(t,b)$ as a sum over $T$, define
\[
  \tau(c)=\eta(c^2+1)
  =
  \begin{cases}
    1,&c\in Y,\\
    -1,&c\in T\setminus Y.
  \end{cases}
\]
Since $\mathcal A_3=Y\mathbin{\dot\cup}(-Y)$, we have
\[
\begin{aligned}
  K(t,b)
  &=\sum_{y\in Y}\bigl(\Phi(by)+\Phi(-by)\bigr)\\
  &=\frac12\sum_{c\in T}
    (1+\tau(c))\bigl(\Phi(bc)+\Phi(-bc)\bigr)\\
  &=-\frac q2+\frac12\sum_{c\in T}
    \tau(c)\bigl(\Phi(bc)+\Phi(-bc)\bigr),
\end{aligned}
\]
where the last equality follows from
\eqref{p3:eq:Phi-sum}.
This leads us to define
\[
  \mathcal H(b)
  =\sum_{c\in T}\tau(c)\bigl(\Phi(bc)+\Phi(-bc)\bigr).
\]
Then $\mathcal H(b)=q+2K(t,b)\in\mathbb Z$.
Since $q$ is odd, $q\mid K(t,b)$ is equivalent to
$q\mid\mathcal H(b)$.
Also, $\mathcal H(-b)=\mathcal H(b)$, so it suffices
to prove $q\mid\mathcal H(b)$ for $b\in T$.

Let $\nu$, $\theta$, and $s_3$ be as in
Section~\ref{prel:sec:valuation}, with $\nu(3)=1$.
For $\chi\in\widehat T$, put
\[
  \widehat{\mathcal H}(\chi)
  =\sum_{b\in T}\mathcal H(b)\chi(b).
\]
By the Fourier inversion formula
\eqref{prel:eq:Fourier-inversion},
\[
  \mathcal H(b)
  =\frac{2}{q-1}
   \sum_{\chi\in\widehat T}
   \widehat{\mathcal H}(\chi)\chi(b)^{-1}
  \qquad(b\in T).
\]
Since $\frac{2}{q-1}$ and $\chi(b)^{-1}$ have
valuation zero, the inversion formula shows that,
to prove $q\mid\mathcal H(b)$ for every $b\in T$,
it suffices to prove $ \nu\bigl(\widehat{\mathcal H}(\chi)\bigr)\ge h$ for every $\chi\in\widehat T$.

To combine the sums over $T$ and $-T$ into a sum
over $\F_q^*$, we extend each $\chi\in\widehat T$
to a character of $\F_q^*$ by setting
$\chi(-c)=\chi(c)$ for $c\in T$.
This is the unique extension satisfying $\chi(-1)=1$.
We use the same notation for this extension.

We denote the Fourier transform of $\tau$ on $T$ by
\[
  \widehat\tau(\chi)
  =\sum_{c\in T}\tau(c)\chi(c)
  \qquad(\chi\in\widehat T).
\]
For each $c\in T$, as $b$ runs through $T$, so does $a=bc$.
Using $\chi(-a)=\chi(a)$ and
$\F_q^*=T\mathbin{\dot\cup}(-T)$, we obtain
\begin{equation}\label{p3:eq:product}
\begin{aligned}
  \widehat{\mathcal H}(\chi)
  &=\sum_{b\in T}\sum_{c\in T}
    \tau(c)\bigl(\Phi(bc)+\Phi(-bc)\bigr)\chi(b)\\
  &=\sum_{c\in T}\tau(c)\chi(c)^{-1}
    \sum_{a\in T}\bigl(\Phi(a)+\Phi(-a)\bigr)\chi(a)\\
  &=\widehat\tau(\chi^{-1})
    \sum_{a\in\F_q^*}\Phi(a)\chi(a).
\end{aligned}
\end{equation}
For the principal character, we have
\[
  \widehat\tau(1)
  =\sum_{c\in T}\tau(c)
  =2|Y|-|T|
  =-1.
\]
Together with \eqref{p3:eq:product} and
\eqref{p3:eq:Phi-sum}, this gives $ \widehat{\mathcal H}(1)=(-1)(-q)=q$.

Now let $\chi\in\widehat T$ be nonprincipal.
Since its extension satisfies $\chi(-1)=1$, we may write
$\chi=\theta^{-2j}$ with $1\le j<\frac{q-1}{2}$,
where $\theta$ is the Teichm\"uller character of
$\F_q^*$ defined in Section~\ref{prel:sec:valuation}.
We estimate the valuations of the two factors on the
right-hand side of \eqref{p3:eq:product} separately.

We first consider $\widehat\tau(\chi^{-1})$.
For $c\in T$, we have $ \tau(c^{-1})
  =\eta\left(c^{-2}+1\right)
  =\eta(c^2+1)
  =\tau(c)$.
Replacing $c$ with $c^{-1}$ in the sum defining
$\widehat\tau(\chi^{-1})$ therefore gives
$\widehat\tau(\chi^{-1})=\widehat\tau(\chi)$.
Put $\rho=\theta^{-j}$, so that $\chi(c)=\rho(c^2)$.
Using $\chi(-c)=\chi(c)$ and then substituting $u=c^2$,
we obtain
\[
\begin{aligned}
  \widehat\tau(\chi)
  &=\sum_{c\in T}\eta(c^2+1)\chi(c)\\
  &=\frac12\sum_{c\in\F_q^*}\eta(c^2+1)\chi(c)\\
  &=\frac12\sum_{u\in\F_q^*}
    (1+\eta(u))\eta(u+1)\rho(u)\\
  &=\frac{\rho(-1)}2
    \bigl(J_q(\rho,\eta)-J_q(\rho\eta,\eta)\bigr).
\end{aligned}
\]
Here the third equality uses the fact that
$u\in\F_q^*$ has $1+\eta(u)$ square roots in $\F_q$.
The last equality follows by replacing $u$ with $-u$
and using $\eta(-1)=-1$.

For $1\le j<\frac{q-1}{2}$, the characters
$\rho=\theta^{-j}$, $\eta=\theta^{-\frac{q-1}{2}}$, and $\rho\eta=\theta^{-j-\frac{q-1}{2}}$ are all nonprincipal. To evaluate the two Jacobi sums, put
\[
  D_j=s_3\left(j+\frac{q-1}{2}\right)-s_3(j).
\]
By \eqref{prelim:eq:jacobi-valuation} and
$s_3(\frac{q-1}{2})=h$, we obtain
\[
  \nu\bigl(J_q(\rho,\eta)\bigr)
  =\frac{s_3(j)+h-s_3(j+\frac{q-1}{2})}{2}
  =\frac{h-D_j}{2}
\]
and
\[
  \nu\bigl(J_q(\rho\eta,\eta)\bigr)
  =\frac{s_3(j+\frac{q-1}{2})+h-s_3(j)}{2}
  =\frac{h+D_j}{2}.
\]
An integer and its ternary digit sum have the same parity,
so $D_j\equiv\frac{q-1}{2}\equiv1\pmod2$.
Thus $D_j\ne0$, and the two Jacobi sums have distinct valuations.
The valuation of their difference is therefore the smaller
of the two valuations.
As $\nu(\frac{\rho(-1)}2)=0$, we obtain
\begin{equation}\label{p3:eq:tau-valuation}
\begin{aligned}
  \nu\bigl(\widehat\tau(\chi^{-1})\bigr)
  &=\nu\bigl(\widehat\tau(\chi)\bigr)\\
  &=\min\left\{\frac{h-D_j}{2},\frac{h+D_j}{2}\right\}\\
  &=\frac{h-|D_j|}{2}.
\end{aligned}
\end{equation}

We next consider $\sum_{a\in\F_q^*}\Phi(a)\chi(a)$.
For this estimate, we first express $\Phi(a)$
in terms of a quadratic Gauss sum. In this case, $\alpha\neq 0$. The substitution $\lambda=w+\frac{\beta}{\alpha}$ gives
\[
  \Nm(t+w+\frac{\beta}{\alpha})=w^3+\alpha w^2+u_0,
\]
where $u_0=\gamma-\frac{\beta^2}{\alpha}+\frac{\beta^3}{\alpha^3}
=\Nm(t+\frac{\beta}{\alpha})\ne0$, since $t\notin\F_q$.
Consequently,
\[
  \Phi(a)
  =\psi_{\F_q}(au_0)
   \sum_{w\in\F_q}
   \psi_{\F_q}(a\alpha w^2+a^{\frac{1}{3}}w).
\]
Applying Lemma~\ref{prel:lem:quadratic} in characteristic $3$,
we obtain
\begin{equation}\label{p3:eq:Gaussian}
\begin{aligned}
  \Phi(a)
  &=\eta(a\alpha)G_q(\eta)
    \psi_{\F_q}\left(au_0-\frac{a^{\frac{2}{3}}}{a\alpha}\right)\\
  &=\eta(a\alpha)G_q(\eta)
    \psi_{\F_q}(u_0a+\frac{v_0}{a}),
\end{aligned}
\end{equation}
where $v_0=-\alpha^{-3}$.
The second equality uses $\tr(x^3)=\tr(x)$.
Both $u_0$ and $v_0$ are nonzero. Put $k=2j+\frac{q-1}{2}$, so that
$\chi\eta=\theta^{-k}$.
By \eqref{p3:eq:Gaussian},
\[
  \sum_{a\in\F_q^*}\Phi(a)\chi(a)
  =\eta(\alpha)G_q(\eta)
   \sum_{a\in\F_q^*}\theta^{-k}(a)
   \psi_{\F_q}\left(u_0a+\frac{v_0}{a}\right).
\]
To estimate the remaining sum, write
\[
  \psi_{\F_q}\left(u_0a+\frac{v_0}{a}\right)
  =\psi_{\F_q}(u_0a)
   \psi_{\F_q}\left(\frac{v_0}{a}\right)
\]
and apply Lemma~\ref{prel:lem:expansion} to both factors.
Since $u_0,v_0\ne0$, this gives
\begin{equation}\label{p3:eq:Fourier}
\begin{aligned}
  &\sum_{a\in\F_q^*}\theta^{-k}(a)
    \psi_{\F_q}\left(u_0a+\frac{v_0}{a}\right)\\
  &\quad=\frac1{(q-1)^2}
    \sum_{i,\ell=0}^{q-2}
    G_q(\theta^{-i})G_q(\theta^{-\ell})
    \theta^i(u_0)\theta^\ell(v_0)
    \sum_{a\in\F_q^*}\theta^{i-\ell-k}(a)\\
  &\quad=\frac1{q-1}\sum_{\ell=0}^{q-2}
    G_q(\theta^{-\ell-k})G_q(\theta^{-\ell})
    \theta^{\ell+k}(u_0)\theta^\ell(v_0).
\end{aligned}
\end{equation}
The last equality follows from the orthogonality relation
for multiplicative characters. The inner sum is $q-1$
when $i\equiv\ell+k\pmod{q-1}$ and zero otherwise.

By Theorem~\ref{prel:thm:Stickelberger},
\[
  \nu\bigl(G_q(\theta^{-\ell-k})G_q(\theta^{-\ell})\bigr)
  =\frac{s_3(\ell+k)+s_3(\ell)}{2}.
\]
Since $k=2j+\frac{q-1}{2}$,
Lemma~\ref{p3:lem:carry} gives $s_3(\ell+k)+s_3(\ell) \ge |D_j|$.
Consequently, each product of Gauss sums in
\eqref{p3:eq:Fourier} has valuation at least
$\frac{|D_j|}{2}$.
This also applies when either multiplicative character
in the Gauss sums is principal.
Since $\frac1{q-1}$, $\theta^{\ell+k}(u_0)$,
and $\theta^\ell(v_0)$ have valuation zero,
\eqref{p3:eq:Fourier} yields
\[
  \nu\left(
    \sum_{a\in\F_q^*}\theta^{-k}(a)
    \psi_{\F_q}\left(u_0a+\frac{v_0}{a}\right)
  \right)
  \ge\frac{|D_j|}{2}.
\]
To complete the estimate for
$\sum_{a\in\F_q^*}\Phi(a)\chi(a)$, we account for
the factor $\eta(\alpha)G_q(\eta)$.
We have $\nu(\eta(\alpha))=0$ and $ \nu(G_q(\eta))
  =\frac{s_3(\frac{q-1}{2})}{2}
  =\frac h2$. Therefore, we obtain
\begin{equation}\label{p3:eq:Phi-valuation}
  \nu\left(\sum_{a\in\F_q^*}\Phi(a)\chi(a)\right)
  \ge\frac{h+|D_j|}{2}.
\end{equation}

Combining \eqref{p3:eq:tau-valuation} and
\eqref{p3:eq:Phi-valuation} with
\eqref{p3:eq:product}, we obtain
\[
\begin{aligned}
  \nu\bigl(\widehat{\mathcal H}(\chi)\bigr)
  &=\nu\bigl(\widehat\tau(\chi^{-1})\bigr)
    +\nu\left(\sum_{a\in\F_q^*}\Phi(a)\chi(a)\right)\\
  &\ge\frac{h-|D_j|}{2}+\frac{h+|D_j|}{2}
   =h.
\end{aligned}
\]

Together with $\widehat{\mathcal H}(1)=q$, this shows that
$\nu(\widehat{\mathcal H}(\chi))\ge h$
for every $\chi\in\widehat T$.
Therefore, $q\mid K(t,b)$ for every $b\in\F_q^*$.
\end{proof}

By Lemma~\ref{p3:lem:divisibility} and \eqref{p3:eq:fK},
$f(1,a\xi)\in\mathbb Z$ for every $a\in\F_q^*$ and $\xi\in L$.
Hence $f$ is integer-valued, and
Proposition~\ref{common:prop:boolean} gives
$f(r,s)\in\{0,1\}$ whenever $(r,s)\ne(0,0)$.

We now describe the set $S$ in \eqref{common:eq:S}
in terms of an absolute trace condition.
For $z\in W\setminus\{0\}$, define
\begin{equation}\label{p3:eq:T}
  T_z
  =\#\left\{
    (c,u)\in\mathcal A_3\times\F_{q^3}:
    \phi_1(u)=cz,\ \tr(\Nm(u))=0
  \right\}.
\end{equation}
To express this count in terms of the sums considered above,
write $z=a\xi$ with $a\in\F_q^*$ and $\xi\in L$,
as in \eqref{common:eq:labels}.
Recall that $\phi_1(t_\xi)=\xi$ and $\ker\phi_1=\F_q$.
For each $c\in\mathcal A_3$, the solutions of
$\phi_1(u)=ca\xi$ are precisely
$u=ca(t_\xi+\lambda)$ with $\lambda\in\F_q$, so
\[
  \Nm(u)=a^3c^3\Nm(t_\xi+\lambda).
\]
Since $ \eta\bigl((c^3)^2+1\bigr)
  =\eta\bigl((c^2+1)^3\bigr)
  =\eta(c^2+1)$ for $c\in\F_q^*$,
cubing permutes $\mathcal A_3$.
Substituting $y=c^3$ therefore gives
\begin{equation}\label{p3:eq:T-count}
  T_z
  =\#\left\{
    (y,\lambda)\in\mathcal A_3\times\F_q:
    \tr\bigl(a^3y\Nm(t_\xi+\lambda)\bigr)=0
  \right\}.
\end{equation}

We now use this count to evaluate $K(t_\xi,a^3)$
appearing in \eqref{p3:eq:fK}. The sum $K(t_\xi,a^3)$ contains $q|\mathcal A_3|$ terms.
By \eqref{p3:eq:T-count}, exactly $T_z$ of these terms
satisfy $\tr(a^3y\Nm(t_\xi+\lambda))=0$,
while the remaining $q|\mathcal A_3|-T_z$ have nonzero trace. Since $-\mathcal A_3=\mathcal A_3$, we pair the terms
indexed by $(y,\lambda)$ and $(-y,\lambda)$.
These are distinct terms because $y\ne0$ and the
characteristic is $3$.
Their trace values are negatives of each other,
so both are zero or both are nonzero.
Thus the $T_z$ terms with trace zero form
$\frac{T_z}{2}$ pairs, and the remaining terms form
$\frac{q|\mathcal A_3|-T_z}{2}$ pairs.
By \eqref{p3:eq:pair}, each pair contributes $2$
in the first case and $-1$ in the second.
Consequently,

\begin{equation}\label{p3:eq:K-count}
\begin{aligned}
  K(t_\xi,a^3)
  &=2\cdot\frac{T_z}{2}
    -\frac{q|\mathcal A_3|-T_z}{2}\\
  &=\frac{3T_z-q|\mathcal A_3|}{2}\\
  &=\frac{6T_z-q(q-3)}{4},
\end{aligned}
\end{equation}
where we used $|\mathcal A_3|=\frac{q-3}{2}$.

Combining \eqref{p3:eq:K-count} with \eqref{p3:eq:fK},
and recalling that $z=a\xi$, we obtain
\[
  f(1,z)
  =-\frac{K(t_\xi,a^3)}{q}
  =\frac{q(q-3)-6T_z}{4q}.
\]
Since $f(1,z)\in\{0,1\}$, it follows that
\[
  T_z\in
  \left\{\frac{q(q-7)}{6},\frac{q(q-3)}{6}\right\}.
\]
The smaller value occurs exactly when $f(1,z)=1$.
We can therefore state the construction as follows.

\begin{theorem}\label{p3:thm:ternary}
Let $q=3^h$, where $h>1$ is odd, and let $T_z$
be defined by \eqref{p3:eq:T}.
Put
\[
  S=\left\{
    z\in W\setminus\{0\}:T_z=\frac{q(q-7)}6
  \right\},
\]
and
\[
  \mathcal M
  =\{\langle(\mu,\mu^{-1}z)\rangle_{\F_q}:
      \mu\in C,\ z\in S\}.
\]
Let $\mathcal L$ be the line set corresponding to
$\mathcal M$ under the Klein correspondence.
Then $\mathcal L$ is a Cameron--Liebler line class
in $\mathrm{PG}(3,q)$ with parameter
$x=\frac{(q-3)(q+1)}{2}$ and is invariant under a cyclic group
of collineations of $\mathrm{PG}(3,q)$
of order $q^2+q+1$.
\end{theorem}

\begin{proof}
For $\mathcal A=\mathcal A_3$ defined in \eqref{p3:eq:A},
the preceding calculations show that the corresponding
function $f$ is integer-valued and that
$S=\{z\in W\setminus\{0\}:f(1,z)=1\}$.
Since $|\mathcal A_3|=\frac{q-3}{2}$,
the result follows from Theorem~\ref{common:thm:CL}.
\end{proof}

\begin{remark}
For $q=27$, this construction gives a Cameron--Liebler
line class with parameter $x=336$.
\end{remark}

\section{The construction for $q\equiv11\pmod{12}$}
\label{sec:odd-extension}

In this section, we extend the construction with
parameter $x=\frac{(q-3)(q+1)}{2}$ given in
Section~\ref{sec:ternary} to all prime powers
$q\equiv11\pmod{12}$.
We retain the notation of Section~\ref{sec:common}.

Let $\eta$ be the quadratic character of $\F_q^*$
with $\eta(0)=0$. Put
\[
  \mathcal T=
  \left\{\frac{1}{s^3-1}:
  s\in\F_q\setminus\{1\},\
  \eta(s^2+s+1)=1\right\}.
\]
We first show that $|\mathcal T|=\frac{q-3}{2}$ and
\begin{equation}\label{ext:eq:T-properties}
  \sum_{t\in\mathcal T}\eta(t)=0.
\end{equation}
Since $q\equiv2\pmod3$, cubing permutes $\F_q$.
Thus $s^2+s+1$ has no root in $\F_q$,
and hence $\eta(-3)=-1$.
As $q\equiv3\pmod4$, we have $\eta(-1)=-1$,
which implies $\eta(3)=1$.
Since $s=1$ satisfies $\eta(s^2+s+1)=1$, we obtain
\[
\begin{aligned}
  |\mathcal T|
  &=\frac12\sum_{s\in\F_q\setminus\{1\}}
    \bigl(1+\eta(s^2+s+1)\bigr)\\
  &=\frac12\left(q+\sum_{s\in\F_q}
    \eta(s^2+s+1)\right)-\frac{1}{2}(1+\eta(3))\\
  &=\frac{q-3}{2},
\end{aligned}
\]
where the third equality follows from
$\sum_{s\in\F_q}\eta(s^2+s+1)=-1$ by
\cite[Theorem~5.48]{LidlNiederreiter}.
Furthermore, using $s^3-1=(s-1)(s^2+s+1)$,
we have
\[
\begin{aligned}
  \sum_{t\in\mathcal T}\eta(t)
  &=\frac12\sum_{s\in\F_q}
    \eta(s^3-1)\bigl(1+\eta(s^2+s+1)\bigr)\\
  &=\frac12\sum_{s\in\F_q}
    \bigl(\eta(s^3-1)+\eta(s-1)\bigr)\\
  &=0,
\end{aligned}
\]
where the last equality follows from the fact that
both $s^3-1$ and $s-1$ run through $\F_q$
as $s$ runs through $\F_q$.

In the construction of Section~\ref{sec:common},
we now take
\begin{equation}\label{ext:eq:g}
  g(u)=-\sum_{t\in\mathcal T}\eta(1-t\Nm(u))
\end{equation}
for $u\in\F_{q^3}$. Let $f$ be defined by \eqref{common:eq:f}
with this choice of $g$. Using \eqref{ext:eq:T-properties}, we show that
the first two moments of $g$ have the same expressions
as those in Section~\ref{sec:common}, with
$|\mathcal A|$ replaced by $|\mathcal T|$.

\begin{lemma}\label{ext:lem:moments}
We have
\[
  \sum_{u\in\F_{q^3}}g(u)
  =q(q+1)|\mathcal T|
\]
and
\[
  \sum_{u\in\F_{q^3}}g(u)^2
  =q(q^2+q+1)|\mathcal T|
    -q(q+1)|\mathcal T|^2.
\]
\end{lemma}

\begin{proof}
Clearly, $g(0)=-|\mathcal T|$.
Since each element of $\F_q^*$ has exactly
$q^2+q+1$ preimages under the norm map from
$\F_{q^3}$ to $\F_q$, we have
\[
\begin{aligned}
  \sum_{u\in\F_{q^3}}g(u)
  &=-\sum_{u\in\F_{q^3}}\sum_{t\in\mathcal T}
    \eta(1-t\Nm(u))\\
  &=g(0)-\sum_{t\in\mathcal T}
    \sum_{u\in\F_{q^3}^*}\eta(1-t\Nm(u))\\
  &=g(0)-(q^2+q+1)\sum_{t\in\mathcal T}
    \sum_{d\in\F_q^*}\eta(1-td)\\
  &=-|\mathcal T|+(q^2+q+1)|\mathcal T|\\
  &=q(q+1)|\mathcal T|,
\end{aligned}
\]
where the fourth equality follows from
\[
  \sum_{d\in\F_q^*}\eta(1-td)
  =\sum_{x\in\F_q^*}\eta(1-x)=-\eta(1)+\sum_{y\in\F_q}\eta(y)=-1
\]
for every $t\in\mathcal T$.

We next compute the second moment of $g$.
Expanding the square of the sum in \eqref{ext:eq:g}
leads us to consider the character sums
\[
  \sum_{d\in\F_q}\eta(1-td)\eta(1-t'd),
\] for $t,t'\in\mathcal T$. If $t=t'$, then
\[
  \sum_{d\in\F_q}\eta(1-td)^2=q-1,
\] since the summand is zero for $d=t^{-1}$
and is equal to one otherwise.
If $t\ne t'$, we obtain from
\cite[Theorem~5.48]{LidlNiederreiter} that
\[
\begin{aligned}
  \sum_{d\in\F_q}\eta(1-td)\eta(1-t'd)
  &=\sum_{d\in\F_q}
    \eta\bigl(tt'd^2-(t+t')d+1\bigr)\\
  &=-\eta(tt'),
\end{aligned}
\] 
since the discriminant of
$tt'd^2-(t+t')d+1$ is
$(t+t')^2-4tt'=(t-t')^2\ne0$.
Combining the two cases, we obtain
\[
\begin{aligned}
  \sum_{d\in\F_q}
  \left(\sum_{t\in\mathcal T}\eta(1-td)\right)^2
  &=\sum_{t,t'\in\mathcal T}
    \sum_{d\in\F_q}\eta(1-td)\eta(1-t'd)\\
  &=(q-1)|\mathcal T|
    -\sum_{\substack{t,t'\in\mathcal T\\t\ne t'}}
    \eta(tt')\\
  &=(q-1)|\mathcal T|
    -\left(\sum_{t\in\mathcal T}\eta(t)\right)^2
    +\sum_{t\in\mathcal T}\eta(t)^2\\
  &=q|\mathcal T|,
\end{aligned}
\]
where the last equality follows from
\eqref{ext:eq:T-properties}.
Consequently,
\[
\begin{aligned}
  \sum_{u\in\F_{q^3}}g(u)^2
  &=g(0)^2+\sum_{u\in\F_{q^3}^*}
    \left(\sum_{t\in\mathcal T}
    \eta(1-t\Nm(u))\right)^2\\
  &=g(0)^2+(q^2+q+1)
    \sum_{d\in\F_q^*}
    \left(\sum_{t\in\mathcal T}
    \eta(1-td)\right)^2\\
  &=|\mathcal T|^2+(q^2+q+1)
    \bigl(q|\mathcal T|-|\mathcal T|^2\bigr)\\
  &=q(q^2+q+1)|\mathcal T|
    -q(q+1)|\mathcal T|^2,
\end{aligned}
\]
where the third equality follows from the preceding
identity. This completes the proof.
\end{proof}
We next show that the properties of $f$ in
Theorem~\ref{common:thm:f-properties}(ii) and (iii)
remain valid for the present choice of $g$. For $r\ne0$, by Lemma~\ref{common:lem:linear-map},
we have $\ker\phi_r=r\F_q$.
Thus, by \eqref{common:eq:f} and 	\eqref{ext:eq:g}, we obtain
\[
\begin{aligned}
  f(r,0)
  &=\frac{1}{q}\sum_{\lambda\in\F_q}g(r\lambda)\\
  &=-\frac{1}{q}\sum_{t\in\mathcal T}\sum_{\lambda\in\F_q}
    \eta(1-t\Nm(r)\lambda^3)\\
  &=0,
\end{aligned}
\]
where the last equality follows from the fact that
cubing permutes $\F_q$ and $t\Nm(r)\ne0$.
The remaining properties in
Theorem~\ref{common:thm:f-properties}(ii)
follow as before.
Moreover, since $g(\mu u)=g(u)$ for every $\mu\in C$,
the proof of Theorem~\ref{common:thm:f-properties}(iii)
applies without change.

As in Section~\ref{sec:common}, it remains to
establish the integrality of $f$.
To this end, we first express $g(u)$ in terms
of the number of solutions of a cubic equation
over $\F_q$.

\begin{lemma}\label{ext:lem:count}
For each $u\in\F_{q^3}$, the equation
\begin{equation}\label{ext:eq:cubic}
  (y-1)(y^2+y+1-z^2)=\Nm(u)
\end{equation}
has exactly $q-2g(u)$ solutions
$(y,z)\in\F_q^2$.
\end{lemma}

\begin{proof}
Suppose first that $u=0$.
If $y=1$, then $z$ can be chosen arbitrarily
in $\F_q$.
If $y\ne1$, then \eqref{ext:eq:cubic} reduces to
\[
  z^2=y^2+y+1.
\]
By the definition of $\mathcal T$, the total number
of solutions is $q+2|\mathcal T|=q-2g(0)$.

Now suppose that $u\ne0$ and put $d=\Nm(u)$.
Since $d\ne0$, we have $y\ne1$, and hence
\eqref{ext:eq:cubic} is equivalent to
\[
  z^2=y^2+y+1-\frac{d}{y-1}.
\]
For each $y\in\F_q\setminus\{1\}$, the number
of choices for $z$ is $1+\eta\left(y^2+y+1-\frac{d}{y-1}\right)$. Thus the number of solutions of
\eqref{ext:eq:cubic} is
\begin{equation}\label{ext:eq:number}
  q-1+\sum_{y\in\F_q\setminus\{1\}}
  \eta\left(y^2+y+1-\frac{d}{y-1}\right).
\end{equation}
We now express the character sum in
\eqref{ext:eq:number} in terms of $g(u)$.
Since $y^3-1=(y-1)(y^2+y+1)$, we have
\[
  \eta\left(y^2+y+1-\frac{d}{y-1}\right)
  =\eta(y^2+y+1)
   \eta\left(1-\frac{d}{y^3-1}\right).
\]
As $y$ runs through $\F_q\setminus\{1\}$,
$t=(y^3-1)^{-1}$ runs through $\F_q^*$.
By the definition of $\mathcal T$, we have
$\eta(y^2+y+1)=1$ if $t\in\mathcal T$
and $\eta(y^2+y+1)=-1$ otherwise. Consequently,
\[
\begin{aligned}
  &\sum_{y\in\F_q\setminus\{1\}}
  \eta\left(y^2+y+1-\frac{d}{y-1}\right)\\
  &=\sum_{y\in\F_q\setminus\{1\}}\eta(y^2+y+1)
   \eta\left(1-\frac{d}{y^3-1}\right)\\
  &\quad=\sum_{t\in\mathcal T}\eta(1-td)
    -\sum_{t\in\F_q^*\setminus\mathcal T}\eta(1-td)\\
  &\quad=2\sum_{t\in\mathcal T}\eta(1-td)
    -\sum_{t\in\F_q^*}\eta(1-td)\\
  &\quad=1-2g(u),
\end{aligned}
\]
where the last equality follows from
\eqref{ext:eq:g} and
$\sum_{t\in\F_q^*}\eta(1-td)=-1$. Substituting this into \eqref{ext:eq:number},
we conclude that the number of solutions of
\eqref{ext:eq:cubic} is
\[
  q-1+1-2g(u)=q-2g(u).
\]
This completes the proof.
\end{proof}

We are now in a position to prove the integrality
of $f$ by applying Ax's divisibility theorem
\cite{Ax}.

\begin{lemma}\label{ext:lem:integrality}
For all $r,s\in\F_{q^3}$, we have
$f(r,s)\in\mathbb Z$.
\end{lemma}

\begin{proof}
By Lemma~\ref{ext:lem:moments}, we have
$f(0,0)=(q+1)|\mathcal T|$.
Clearly, $f(0,s)=0$ for $s\ne0$.

Let $r\in\F_{q^3}^*$.
By Lemma~\ref{common:lem:linear-map},
we have $\ker\phi_r=r\F_q$.
If $s\notin\operatorname{im}\phi_r$, then $f(r,s)=0$
by \eqref{common:eq:f}. Otherwise, choose $u\in\F_{q^3}$ such
that $\phi_r(u)=s$. Then
\[
  f(r,s)=\frac1q\sum_{\lambda\in\F_q}g(u+r\lambda).
\]
It therefore suffices to show that
\begin{equation}\label{ext:eq:div}
  q\mid\sum_{\lambda\in\F_q}g(u+r\lambda)
\end{equation}
for every $u\in\F_{q^3}$. To this end, we express the sum in 	\eqref{ext:eq:div} in terms
of the number of zeros of a homogeneous cubic
polynomial in four variables over $\F_q$. For indeterminates $X$ and $T$, put
\[
  \Nm(Xr+Tu)
  :=\prod_{i=0}^{2}(Xr^{q^i}+Tu^{q^i}).
\]
Since the Frobenius automorphism $a\mapsto a^q$
acting on the coefficients cyclically permutes
the three factors, we have
$\Nm(Xr+Tu)\in\F_q[X,T]$.
This definition agrees with the usual norm
when $X,T$ take values in $\F_q$.
Consider the homogeneous cubic polynomial
\[
  P(X,Y,Z,T)
  =(Y-T)(Y^2+YT+T^2-Z^2)-\Nm(Xr+Tu)
\]
over $\F_q$. Let $N_P$ denote the number of zeros
of $P$ in $\F_q^4$. We now compute $N_P$ by considering the two cases
$T=0$ and $T\ne 0$ separately.

If $T=0$, then
\[
  Y(Y^2-Z^2)=X^3\Nm(r).
\]
Since cubing permutes $\F_q$ and $\Nm(r)\ne0$,
each pair $(Y,Z)\in\F_q^2$ determines a unique
$X\in\F_q$.
Hence there are exactly $q^2$ solutions with $T=0$.

If $T\ne0$, dividing the equation $P(X,Y,Z,T)=0$
by $T^3$ gives
\[
  (y-1)(y^2+y+1-z^2)=\Nm(u+r\lambda),
\]
where $\lambda=X/T$, $y=Y/T$ and $z=Z/T$.
By Lemma~\ref{ext:lem:count}, for each fixed
$\lambda\in\F_q$, the number of solutions
$(y,z)\in\F_q^2$ is $q-2g(u+r\lambda)$.
For each such triple $(\lambda,y,z)$ and
each $T\in\F_q^*$, there is a unique
corresponding solution
\[
  (X,Y,Z,T)=(T\lambda,Ty,Tz,T).
\]
Consequently,
\[
\begin{aligned}
  N_P
  &=q^2+(q-1)\sum_{\lambda\in\F_q}
    \bigl(q-2g(u+r\lambda)\bigr)\\
  &=q^3-2(q-1)\sum_{\lambda\in\F_q}g(u+r\lambda).
\end{aligned}
\]

Since $P$ is a polynomial of degree three in
four variables over $\F_q$, Ax's divisibility
theorem \cite{Ax} gives $q\mid N_P$.
As $\gcd(q,2(q-1))=1$, we obtain
\eqref{ext:eq:div}, as required.
\end{proof}

We can now state the construction as follows.

\begin{theorem}\label{ext:thm:odd}
Let $q\equiv11\pmod{12}$ be a prime power.
Let $g$ be defined by 	\eqref{ext:eq:g} and $f$ by
\eqref{common:eq:f}.
Put
\[
  S=\{z\in W\setminus\{0\}:f(1,z)=1\},
\]
and
\[
  \mathcal M
  =\{\langle(\mu,\mu^{-1}z)\rangle_{\F_q}:
      \mu\in C,\ z\in S\}.
\]
Let $\mathcal L$ be the line set corresponding to
$\mathcal M$ under the Klein correspondence.
Then $\mathcal L$ is a Cameron--Liebler line class
in $\mathrm{PG}(3,q)$ with parameter
$x=\frac{(q-3)(q+1)}{2}$ and is invariant under a
cyclic group of collineations of $\mathrm{PG}(3,q)$
of order $q^2+q+1$.
\end{theorem}

\begin{proof}
Put $x=(q+1)|\mathcal T|=\frac{(q-3)(q+1)}{2}$.
By Lemma~\ref{ext:lem:moments}, the first two
moments of $g$ are given by the final expressions
in \eqref{common:eq:gfirst} and
\eqref{common:eq:gsecond}, with $|\mathcal A|$
replaced by $|\mathcal T|$.
Thus $f(0,0)=x$.
By Lemma~\ref{ext:lem:integrality}, the same
argument as in the proof of
Proposition~\ref{common:prop:boolean} gives
$f(r,s)\in\{0,1\}$ whenever $(r,s)\ne(0,0)$.

Since the properties in
Theorem~\ref{common:thm:f-properties}(ii) and (iii)
remain valid, we have
\[
  f=\ind_D+x\ind_{\{(0,0)\}},
\]
where $D$ is given by \eqref{common:eq:MD2}
with the present choice of $S$.
Moreover, the derivation of
\eqref{common:eq:character} is independent
of the choice of $g$.
Applying Proposition~\ref{prel:prop:CL}
as in the proof of Theorem~\ref{common:thm:CL},
we conclude that $\mathcal L$ is a
Cameron--Liebler line class with parameter $x$.
The argument concerning the cyclic group action
applies without change.
\end{proof}

Part (i) of Theorem~\ref{thm:main} follows from
Theorem~\ref{p2:thm:binary}.
Part (ii) follows from Theorems~\ref{p3:thm:ternary}
and~\ref{ext:thm:odd} for $q\equiv3\pmod{12}$
and $q\equiv11\pmod{12}$, respectively.

\begin{remark}\label{ext:rem:other-residue}
The same construction applies when
$q\equiv5\pmod{12}$.
In this case, $\eta(3)=-1$, and hence
$|\mathcal T|=\frac{q-1}{2}$.
The preceding arguments yield a Cameron--Liebler
line class with parameter $x=\frac{q^2-1}{2}$.
An infinite family with this parameter was
constructed by Feng, Momihara, and Xiang
\cite{FengMomiharaXiang}.
\end{remark}

\section{Concluding remarks}\label{sec:conclusion}

We have constructed nontrivial Cameron--Liebler
line classes in $\mathrm{PG}(3,q)$ with parameter
$x=\frac{(q-2)(q+1)}{2}$ for $q=2^h$, where $h>1$
is odd, and with parameter
$x=\frac{(q-3)(q+1)}{2}$ for all prime powers
$q>3$ satisfying $q\equiv3,11\pmod{12}$.
Each line class is invariant under a cyclic group
of collineations of order $q^2+q+1$.
These constructions include the parameter pairs
$(q,x)=(32,495)$ and $(27,336)$ previously obtained
by Rodgers \cite{Rodgers}.
For these two values of $q$, it remains to determine
whether our line classes are equivalent, under
collineations or dualities, to any of Rodgers's
examples with the same parameters.

The moment identities show that integrality forces $f$
to take only the values $0$ and $1$ outside the origin.
Together with the character sum criterion, this allows us
to construct Cameron--Liebler line classes by proving
divisibility properties of the associated character sums.
A natural problem is to find other choices of
$\mathcal A$ satisfying the hypotheses of
Theorem~\ref{common:thm:CL}.
More generally, as illustrated in
Section~\ref{sec:odd-extension}, one may also consider
other choices of the function $g$ in \eqref{common:eq:f}.
Such choices could yield infinite families
with different parameters or inequivalent
line classes with the same parameters.
It would also be interesting to determine whether
similar criteria can be developed for Cameron--Liebler
sets in other finite geometries.

\appendix
\section{Auxiliary lemmas}\label{app:auxiliary}
\renewcommand{\thetheorem}{\Alph{section}.\arabic{theorem}}

\begin{lemma}\label{p2:lem:quadratic}
If $P(\varepsilon_1,\varepsilon_2,\ldots,\varepsilon_n)$ is a polynomial
of total degree at most two in $n$ variables over $\F_2$, then
\begin{equation}\label{eq:quadratic-divisibility}
 2^{\lceil\frac{n}{2}\rceil}\ \bigg|\
 \sum_{(\varepsilon_1,\ldots,\varepsilon_n)\in\F_2^n}
      (-1)^{P(\varepsilon_1,\ldots,\varepsilon_n)}.
\end{equation}
\end{lemma}

\begin{proof}
On $\F_2$, we have $\varepsilon_i^2=\varepsilon_i$, so we first replace
each square term by the corresponding linear term without changing the
values of $P$. If the resulting polynomial has total degree at most one,
then it is affine linear. Namely,
\[
 P(\varepsilon_1,\ldots,\varepsilon_n)
       =c_0+c_1\varepsilon_1+\cdots+c_n\varepsilon_n,
\]
and the sum is
\begin{align*}
 &\sum_{(\varepsilon_1,\ldots,\varepsilon_n)\in\F_2^n}
       (-1)^{P(\varepsilon_1,\ldots,\varepsilon_n)}\\
 =&\sum_{(\varepsilon_1,\ldots,\varepsilon_n)\in\F_2^n}
       (-1)^{c_0+c_1\varepsilon_1+\cdots+c_n\varepsilon_n}\\
 =&(-1)^{c_0}
       \sum_{\varepsilon_1\in\F_2}(-1)^{c_1\varepsilon_1}
       \sum_{\varepsilon_2\in\F_2}(-1)^{c_2\varepsilon_2}
       \cdots
       \sum_{\varepsilon_n\in\F_2}(-1)^{c_n\varepsilon_n}.
\end{align*}
Each sum $\sum_{\varepsilon_i\in\F_2}(-1)^{c_i\varepsilon_i}$ is zero
if $c_i\ne0$ and is two if $c_i=0$.
Hence the whole sum is zero when
at least one of $c_1,\ldots,c_n$ is nonzero, and is $(-1)^{c_0}2^n$
otherwise. This proves \eqref{eq:quadratic-divisibility} in this case.

We now prove the result by induction on $n$.
The cases $n=0,1$ are covered by the affine linear case above.
Suppose that $n\ge2$ and that \eqref{eq:quadratic-divisibility}
holds for polynomials of total degree at most two
in fewer than $n$ variables.
We may assume that the resulting polynomial is not affine linear,
so it contains a mixed quadratic term.
After relabeling the variables, write

\[
 \begin{aligned}
 P(\varepsilon_1,\ldots,\varepsilon_n)
   &=\varepsilon_1\varepsilon_2
     +\varepsilon_1A(\varepsilon_3,\ldots,\varepsilon_n)\\
   &\quad+\varepsilon_2B(\varepsilon_3,\ldots,\varepsilon_n)
     +P_0(\varepsilon_3,\ldots,\varepsilon_n),
 \end{aligned}
\]
where $A,B$ are affine linear and $P_0$ has degree at most two.
We have
\begin{align*}
 &\sum_{(\varepsilon_1,\ldots,\varepsilon_n)\in\F_2^n}
       (-1)^{P(\varepsilon_1,\ldots,\varepsilon_n)}\\
 &=\sum_{(\varepsilon_3,\ldots,\varepsilon_n)\in\F_2^{n-2}}
       (-1)^{P_0(\varepsilon_3,\ldots,\varepsilon_n)}
       \sum_{\varepsilon_1\in\F_2}
       (-1)^{\varepsilon_1A(\varepsilon_3,\ldots,\varepsilon_n)}\\
 &\hspace{5em}\cdot\sum_{\varepsilon_2\in\F_2}
       (-1)^{(B(\varepsilon_3,\ldots,\varepsilon_n)
              +\varepsilon_1)\varepsilon_2}\\
 &=\sum_{(\varepsilon_3,\ldots,\varepsilon_n)\in\F_2^{n-2}}
       (-1)^{P_0(\varepsilon_3,\ldots,\varepsilon_n)}
       \sum_{\substack{\varepsilon_1\in\F_2\\
              B(\varepsilon_3,\ldots,\varepsilon_n)=\varepsilon_1}}
       2(-1)^{\varepsilon_1A(\varepsilon_3,\ldots,\varepsilon_n)}\\
 &=2\sum_{(\varepsilon_3,\ldots,\varepsilon_n)\in\F_2^{n-2}}
       (-1)^{A(\varepsilon_3,\ldots,\varepsilon_n)
                B(\varepsilon_3,\ldots,\varepsilon_n)
                +P_0(\varepsilon_3,\ldots,\varepsilon_n)}.
\end{align*}
The exponent in the last line has total degree at most two.
By the induction hypothesis, the remaining sum is divisible by
$2^{\lceil\frac{n-2}{2}\rceil}$.
Hence the original sum is divisible by
$2^{1+\lceil\frac{n-2}{2}\rceil}=2^{\lceil \frac{n}{2}\rceil}$,
as required.
\end{proof}

\begin{lemma}\label{p3:lem:carry}
Let $h\ge1$ be an integer.
For each integer $\ell$, let $s_3(\ell)$ denote the sum of the
ternary digits of the least nonnegative residue of $\ell$
modulo $3^h-1$.
Then, for all integers $j,\ell$,
\begin{equation}\label{p3:eq:carryinequality}
 s_3(\ell)+s_3\left(\ell+2j+\frac{3^h-1}{2}\right)
 \ge
 \left|
 s_3\left(j+\frac{3^h-1}{2}\right)-s_3(j)
 \right|.
\end{equation}
\end{lemma}

\begin{proof}
Since all the digit sums depend only on residue classes
modulo $3^h-1$, we may assume that
$0\le j,\ell\leq 3^h-2$.
Let $b,c\in\{0,\ldots,3^h-2\}$ be determined by
\[
 b\equiv \ell+2j+\frac{3^h-1}{2}\pmod{3^h-1},
 \qquad
 c\equiv j+\frac{3^h-1}{2}\pmod{3^h-1}.
\]
Write the ternary expansions of $j,\ell,b,c$ as
\[
 j=\sum_{i=0}^{h-1}j_i3^i,\qquad
 \ell=\sum_{i=0}^{h-1}\ell_i3^i,\qquad
 b=\sum_{i=0}^{h-1}b_i3^i,\qquad
 c=\sum_{i=0}^{h-1}c_i3^i,
\]
where all digits belong to $\{0,1,2\}$.

We first prove that $s_3(\ell)+s_3(b)\ge s_3(c)-s_3(j)$.
Equivalently, we need to show that
$\sum_{i=0}^{h-1}(\ell_i+b_i+j_i-c_i)\ge0$.
To do this, we construct the cyclic carries for the two additions.
By the choice of $b$ and $c$, there are integers
$r_{h-1}\in\{0,1\}$ and $s_{h-1}\in\{0,1,2,3\}$ such that
\[
 \begin{aligned}
 j+\frac{3^h-1}{2}
   &=c+(3^h-1)r_{h-1},\\
 2j+\frac{3^h-1}{2}+\ell
   &=b+(3^h-1)s_{h-1}.
 \end{aligned}
\]
Hence
\[
 \begin{aligned}
 j+\frac{3^h-1}{2}+r_{h-1}
   &=c+3^h r_{h-1},\\
 2j+\frac{3^h-1}{2}+\ell+s_{h-1}
   &=b+3^h s_{h-1}.
 \end{aligned}
\]
Thus, starting the two ternary additions with carries
$r_{h-1}$ and $s_{h-1}$ produces the digits of $c$ and $b$,
respectively, and returns the same carries after all
$h$ digits have been processed.
Denote the outgoing carries at digit $i$ by
$r_i\in\{0,1\}$ and $s_i\in\{0,1,2,3\}$, respectively,
and take all carry subscripts modulo $h$.
Since $ \frac{3^h-1}{2}=\sum_{i=0}^{h-1}3^i$,
the successive carries satisfy
\begin{equation}\label{p3:eq:carryrecurrences}
 j_i+1+r_{i-1}=c_i+3r_i,\qquad
 2j_i+1+\ell_i+s_{i-1}=b_i+3s_i
 \qquad(0\le i<h).
\end{equation}
The stated ranges follow inductively from the initial
carry bounds and \eqref{p3:eq:carryrecurrences}.

To make each digit contribution nonnegative, we introduce
correction terms of the form
$d(r_{i-1},s_{i-1})-d(r_i,s_i)$.
Define an integer-valued function $d$ on the possible
carry pairs $(r_i,s_i)\in\{0,1\}\times\{0,1,2,3\}$ by
\[
 \begin{gathered}
 d(0,0)=-1,\qquad d(0,1)=-2,\qquad
 d(0,2)=-1,\qquad d(0,3)=0,\\
 d(1,s)=0\qquad(s\in\{0,1,2,3\}).
 \end{gathered}
\]
We claim that, for every $i$,
\begin{equation}\label{p3:eq:carrypotential}
 \ell_i+b_i+j_i-c_i
 +d(r_{i-1},s_{i-1})-d(r_i,s_i)\ge0.
\end{equation}
For fixed $r_{i-1},s_{i-1},j_i,\ell_i$,
the digits $b_i,c_i$ and the carries $r_i,s_i$
are determined by \eqref{p3:eq:carryrecurrences}.
The following table gives the value of the left-hand side
of \eqref{p3:eq:carrypotential} for every choice of
$r_{i-1},s_{i-1},j_i,\ell_i$.
The rows specify the incoming carries $r_{i-1},s_{i-1}$,
and the columns specify the digits $j_i,\ell_i$.

\begin{center}
\setlength{\tabcolsep}{3pt}
\renewcommand{\arraystretch}{1.2}
\begin{tabular}{@{}cc|ccc|ccc|ccc@{}}
\hline
$r_{i-1}$ & $s_{i-1}$
& \multicolumn{3}{c|}{$j_i=0$}
& \multicolumn{3}{c|}{$j_i=1$}
& \multicolumn{3}{c}{$j_i=2$}\\
\cline{3-11}
& &
$\ell_i=0$ & $\ell_i=1$ & $\ell_i=2$ &
$\ell_i=0$ & $\ell_i=1$ & $\ell_i=2$ &
$\ell_i=0$ & $\ell_i=1$ & $\ell_i=2$\\
\hline
0 & 0 & 0 & 2 & 2 & 0 & 2 & 4 & 3 & 2 & 4\\
0 & 1 & 0 & 0 & 2 & 0 & 2 & 0 & 0 & 2 & 4\\
0 & 2 & 0 & 2 & 4 & 2 & 0 & 2 & 2 & 4 & 3\\
0 & 3 & 2 & 4 & 2 & 0 & 2 & 4 & 4 & 3 & 5\\
\hline
1 & 0 & 0 & 2 & 2 & 1 & 3 & 5 & 3 & 2 & 4\\
1 & 1 & 1 & 1 & 3 & 2 & 4 & 3 & 1 & 3 & 5\\
1 & 2 & 0 & 2 & 4 & 3 & 2 & 4 & 2 & 4 & 3\\
1 & 3 & 1 & 3 & 1 & 1 & 3 & 5 & 3 & 2 & 4\\
\hline
\end{tabular}
\end{center}
Every entry is nonnegative, proving
\eqref{p3:eq:carrypotential}.
Since the carries are cyclic,
\[
 \sum_{i=0}^{h-1}
 \bigl(d(r_{i-1},s_{i-1})-d(r_i,s_i)\bigr)=0.
\]
Summing \eqref{p3:eq:carrypotential} over
$i=0,\ldots,h-1$ therefore gives
\[
 s_3(\ell)+s_3(b)\ge s_3(c)-s_3(j).
\]

Finally, replace $j$ by the least nonnegative residue of
$j+\frac{3^h-1}{2}$ modulo $3^h-1$.
This interchanges $j$ and $c$ and leaves $\ell$ and $b$
unchanged.
Applying the inequality just proved gives
\[
 s_3(\ell)+s_3(b)\ge s_3(j)-s_3(c).
\]
Combining the two inequalities proves
\eqref{p3:eq:carryinequality}.
\end{proof}

\section*{Acknowledgements}

This research was supported by the National Key
Research and Development Program of China
(Grant No. 2025YFA1017700).
Qing Xiang was supported by the National Natural
Science Foundation of China (Grant No. 12131011).
Haode Yan was supported by the National Natural
Science Foundation of China (Grant No. 12471494)
and the National Cryptologic Science Fund of China
(Grant No. 2025NCSF02045).
Hanlin Zou was supported by the National Natural
Science Foundation of China (Grant No. 12461061)
and the Yunnan Fundamental Research Projects
(Grant No. 202601AT070176).

\section*{Declaration of generative AI use}

The authors used ChatGPT, under their guidance,
to develop and simplify mathematical arguments,
assist in drafting and proofreading the manuscript,
and improve the English writing.
The authors take full responsibility for the
correctness of all proofs and for any remaining
errors in the manuscript.

\end{document}